%% file: cyclic-cp-dy.tex
\documentclass[10pt,a4paper,pointlessnumbers]{scrartcl}
\usepackage[T1]{fontenc}

\usepackage{amssymb}
\usepackage{amsmath}
\usepackage{amsfonts}
\usepackage{bbm}
\usepackage{amsthm}
\usepackage{lmodern}
\usepackage{mathrsfs}
\usepackage[hidelinks]{hyperref}\usepackage{color}
\usepackage[margin=2.3cm]{geometry}
\usepackage[all,cmtip]{xy}
\usepackage[utf8]{inputenc}
\usepackage{graphicx}
\usepackage{varwidth}
\usepackage{overpic}

\makeatletter
\DeclareRobustCommand{\em}{%
	\@nomath\em \if b\expandafter\@car\f@series\@nil
	\normalfont \else \slshape \fi}
\makeatother
\usepackage{upgreek}	
\usepackage{rotating}
\usepackage{tikz}
\usetikzlibrary{matrix,arrows,decorations.pathmorphing,shapes.geometric}
\usepackage{tikz-cd}
\usepackage{needspace}
\newcommand{\spaceplease}{\needspace{10\baselineskip}}
\usetikzlibrary{decorations.markings}

\usetikzlibrary{backgrounds}\let\Pr\undefined
\newcommand{\Pr}{\catf{Pr}}
\newcommand{\PrL}{\catf{Pr}}
\newcommand{\SkAlg}{\catf{SkAlg}}

\newcommand{\HOM}{\underline{\catf{Hom}}} \newcommand{\END}{\underline{\catf{\End}}}

\newcommand{\blockAT}{\mathbf{\Omega}_{\! \cat{A}}^Z}

\usepackage{tikz-cd}

\usetikzlibrary{decorations.markings}
\usetikzlibrary{backgrounds}

\usepackage{etex}

\tikzstyle{tikzfig}=[baseline=-0.25em,scale=0.5]

\pgfkeys{/tikz/tikzit fill/.initial=0}
\pgfkeys{/tikz/tikzit draw/.initial=0}
\pgfkeys{/tikz/tikzit shape/.initial=0}
\pgfkeys{/tikz/tikzit category/.initial=0}

\pgfdeclarelayer{edgelayer}
\pgfdeclarelayer{nodelayer}
\pgfsetlayers{background,edgelayer,nodelayer,main}

\tikzstyle{none}=[inner sep=0mm]

\newcommand{\tikzfig}[1]{%
	{\tikzstyle{every picture}=[tikzfig]
		\IfFileExists{#1.tikz}
		{\input{#1.tikz}}
		{%
			\IfFileExists{./figures/#1.tikz}
			{\input{./figures/#1.tikz}}
			{\tikz[baseline=-0.5em]{\node[draw=red,font=\color{red},fill=red!10!white] {\textit{#1}};}}%
	}}%
}

\tikzstyle{every loop}=[]

\input{mydiagrams.tikzstyles}
\usetikzlibrary{decorations.pathreplacing,decorations.markings}
\tikzset{
	on each segment/.style={
		decorate,
		decoration={
			show path construction,
			moveto code={},
			lineto code={
				\path [#1]
				(\tikzinputsegmentfirst) -- (\tikzinputsegmentlast);
			},
			curveto code={
				\path [#1] (\tikzinputsegmentfirst)
				.. controls
				(\tikzinputsegmentsupporta) and (\tikzinputsegmentsupportb)
				..
				(\tikzinputsegmentlast);
			},
			closepath code={
				\path [#1]
				(\tikzinputsegmentfirst) -- (\tikzinputsegmentlast);
			},
		},
	},
	mid arrow/.style={postaction={decorate,decoration={
				markings,
				mark=at position .7 with {\arrow[#1]{stealth}}
	}}},
}
\tikzset{%
	link/.style    = { white, double = black, line width = 1.8pt,
		double distance = 0.4pt },
	channel/.style = { white, double = black, line width = 0.8pt,
		double distance = 0.8pt },
}
\tikzset{
	vtx/.style = {circle, fill, inner sep=2pt},
	edg/.style = {thick},
	squig/.style = {decorate, thick,
		decoration={snake, amplitude=.8mm,
			segment length=3mm, post length=2.5mm},
		-{Stealth[length=3mm,width=2.5mm]}}
}

\usetikzlibrary{calc}

\tikzset{%
	blink/.style    = { white, double = blue, line width = 2pt,
		double distance = 1pt },
	channel/.style = { white, double = blue, line width = 2pt,
		double distance = 1pt },
}

\usetikzlibrary{decorations.pathmorphing}

\tikzset{
	vtx/.style   = {circle, fill, inner sep=1.6pt},
	edg/.style   = {thick},
	squig/.style = {->, thick, decorate,
		decoration={snake, amplitude=.6mm,
			segment length=2.5mm, post length=1.5mm}}
}
\tikzset{
	vtx/.style    = {circle, fill, inner sep=2.4pt},
	edg/.style    = {thick},
	casing/.style = {draw=white, line width=6pt}   
}

\tikzstyle{tikzfig}=[baseline=-0.25em,scale=0.5]

\pgfkeys{/tikz/tikzit fill/.initial=0}
\pgfkeys{/tikz/tikzit draw/.initial=0}
\pgfkeys{/tikz/tikzit shape/.initial=0}
\pgfkeys{/tikz/tikzit category/.initial=0}

\pgfdeclarelayer{edgelayer}
\pgfdeclarelayer{nodelayer}
\pgfsetlayers{background,edgelayer,nodelayer,main}

\tikzstyle{none}=[inner sep=0mm]

\usetikzlibrary{arrows.meta,decorations.pathmorphing}

\tikzstyle{every loop}=[]

\usepackage{mathtools}
\mathtoolsset{showonlyrefs}
\usepackage{epstopdf}

\newtheoremstyle{mytheorem}
{\topsep}
{\topsep}
{\slshape}
{0pt}{\bfseries}{.}{ }{\thmname{#1}\thmnumber{ #2}\thmnote{ {\normalfont\slshape(#3)}}}

\newtheoremstyle{mydefinition}
{\topsep}
{\topsep}
{\normalfont}
{0pt}
{\bfseries}
{.}
{ }
{\thmname{#1}\thmnumber{ #2}\thmnote{ {\normalfont\slshape(#3)}}}

\theoremstyle{mytheorem}
\newtheorem{theorem}{Theorem}[section]

\makeatletter
\newtheorem*{rep@theorem}{\rep@title}
\newcommand{\newreptheorem}[2]{%
	\newenvironment{rep#1}[1]{%
		\def\rep@title{#2 \ref{##1}}%
		\begin{rep@theorem}}%
		{\end{rep@theorem}}}
\makeatother

\newreptheorem{theorem}{Theorem}
\newreptheorem{corollary}{Corollary}
\newreptheorem{proposition}{Proposition}
\newtheorem{lemma}[theorem]{Lemma}
\newtheorem{proposition}[theorem]{Proposition}
\newtheorem{corollary}[theorem]{Corollary}
\theoremstyle{mydefinition}
\newtheorem{definition}[theorem]{Definition}

\newtheorem{exx}[theorem]{Example}
\newenvironment{example}
{\pushQED{\qed}\exx}
{\popQED\endexx}
\newtheorem{remm}[theorem]{Remark}
\newenvironment{remark}
{\pushQED{\qed}\remm}
{\popQED\endremm}
\numberwithin{equation}{section}
\usepackage{enumitem}

\newenvironment{pnum}{\begin{enumerate}[topsep=2pt,parsep=2pt,partopsep=2pt,itemsep=0pt,label={(\roman{*})}]}{\end{enumerate}}

\DeclareMathSymbol{\Phiit}{\mathalpha}{letters}{"08}\let\Phi\undefined\newcommand{\Phi}{\Phiit}
\DeclareMathSymbol{\Psiit}{\mathalpha}{letters}{"09}\let\Psi\undefined\newcommand{\Psi}{\Psiit}
\DeclareMathSymbol{\Sigmait}{\mathalpha}{letters}{"06}\let\Sigma\undefined\newcommand{\Sigma}{\Sigmait}
\DeclareMathSymbol{\Xiit}{\mathalpha}{letters}{"04}
\DeclareSymbolFont{extraup}{U}{zavm}{m}{n}
\DeclareMathSymbol{\vardiamond}{\mathalpha}{extraup}{87}
\DeclareMathSymbol{\Lambdait}{\mathalpha}{letters}{"03}\let\Lambda\undefined\newcommand{\Lambda}{\Lambdait}
\DeclareMathSymbol{\Piit}{\mathalpha}{letters}{"05}\let\Pi\undefined\newcommand{\Pi}{\Piit}
\DeclareMathSymbol{\Gammait}{\mathalpha}{letters}{"00}\let\Gamma\undefined\newcommand{\Gamma}{\Gammait}
\DeclareMathSymbol{\Omegait}{\mathalpha}{letters}{"0A}\let\Omega\undefined\newcommand{\Omega}{\Omegait}
\DeclareMathSymbol{\Upsilonit}{\mathalpha}{letters}{"07}\let\Upsilon\undefined\newcommand{\Upsilon}{\Upilonit}
\DeclareMathSymbol{\Thetait}{\mathalpha}{letters}{"02}\let\Theta\undefined\newcommand{\Theta}{\Thetait}

\def\Hom{\catf{Hom}}

\def\End{\catf{End}}
\def\id{\mathrm{id}}
\def\SL{\catf{SL}}

\let\to\undefined\newcommand{\to}{\longrightarrow}
\let\mapsto\undefined\newcommand{\mapsto}{\longmapsto}
\newcommand{\catf}[1]{\mathsf{#1}}
\newcommand{\Proj}{\operatorname{\catf{Proj}}}

\newcommand{\Map}{\catf{Map}}

\def\op{\catf{op}}

\newcommand{\qss}{\cat{O}_\Sigma^\cat{A}}

\def\tr{\catf{tr}\,}
\newcommand{\Ao}{\cat{A}_{\text{\normalfont \bfseries !}}}

\newcommand{\ra}[1]{\xrightarrow{\   #1    \ }}

\newcommand{\Lexf}{\catf{Lex}^\catf{f}}
\newcommand{\Rexf}{\catf{Rex}^\catf{f}}
\newcommand{\Rex}{\catf{Rex}}

\newcommand{\moduli}{\mathfrak{a}}

\newcommand{\act}{\triangleright}\newcommand{\actl}{\triangleleft}\newcommand{\actr}{\triangleleft}
\newcommand{\actcor}{\blacktriangleright}

\newcommand{\colimsub}[1]{\underset{#1}{\operatorname{colim}}\,}

\newcommand{\Vect}{\catf{Vect}}
\newcommand{\vect}{\catf{vect}}

\newcommand{\blockA}{\mathbf{\Omega}_{\! \cat{A}}}

\newcommand{\cat}[1]{\mathcal{#1}}

\let\H\undefined\newcommand{\H}{H^\cat{A}}

\let\C\undefined\newcommand{\C}{C^\cat{A}}

\newcommand{\cp}{\catf{cp}}

\newcommand{\Bimod}{\catf{Bimod}}

\usepackage{dingbat}

\makeatletter
\newcommand{\monthyeardate}{%
	\DTMenglishmonthname{\@dtm@month}, \@dtm@year
}
\makeatother

\setkomafont{caption}{\small\slshape}

\setkomafont{section}{\rmfamily\large}
\setkomafont{subsection}{\normalfont\slshape}
\setkomafont{subsubsection}{\rmfamily}
\setkomafont{subparagraph}{\normalfont\scshape}

\newtheorem*{theorem*}{Theorem}
\newtheorem*{corollary*}{Corollary}

\makeatletter
\renewcommand\section{\@startsection {section}{1}{\z@}%
	{-3.5ex \@plus -1ex \@minus -.2ex}%
	{2.3ex \@plus.2ex}%
	{\normalfont\scshape\centering}}
\makeatother

\usepackage{titlesec}
\titleformat{\subsection}[runin]
{\normalfont\slshape}
{\thesubsection}
{0.5em}
{}
[.]

\usepackage{titletoc}
\dottedcontents{section}[1.5em]{\rmfamily}{1.5em}{0.2cm}
\dottedcontents{subsection}[5em]{\rmfamily}{2.3em}{0.2cm}

\usepackage{dingbat}

\begin{document}

	\begin{center}	\textbf{\large{Cyclic Algebras, cp-Rigidity	 and Davydov-Yetter Homology}} \\ 
		\vspace{1cm}{\large Lukas Müller $^a$,  \quad Lukas Woike $^b$ \quad and \quad Deniz Yeral $^b$ }\\ 	\vspace{5mm}{\slshape $^a$ Ludwig-Maximilians-Universität München
			\\	Department für Physik\\
			Theresienstraße 37\\
			D-80333 München \\
			Germany}	\\[7pt] 	\vspace{5mm}{\slshape  $^b$ Université Bourgogne Europe\\ CNRS\\ IMB UMR 5584\\ F-21000 Dijon\\ France }\end{center}	\vspace{0.3cm}	
	\begin{abstract}\noindent 
		The condition of cp-rigidity of a monoidal category $\mathcal{A}$, i.e.\ the dualizability of every compact projective object, is, when combined with a cp-pivotal structure and a compact monoidal unit, a special case of a cyclic structure on that monoidal category. We use this connection, as well as modular extension techniques, to define a homology theory on surfaces with coefficients in $\mathcal{A}$, essentially by taking a homotopy colimit over configurations of points in the surface. In the finite special case, these homologies are dual to the Davydov-Yetter cohomologies controlling deformations of $\mathcal{A}$. This comparison relies throughout on the monadic approach to Davydov-Yetter cohomology due to Faitg, Gainutdinov, Haferkamp and Schweigert. As a consequence, the Davydov-Yetter (co)homology of a unimodular finite ribbon category $\mathcal{A}$ with coefficients being $2g$ tensor copies of the canonical coend $\mathbb{F}$, with half braiding inherited from the quantum moment map, and the unit $I \in Z(\mathcal{A})$, is shown to come with an action of the mapping class group of the closed surface of genus $g$. We explain how these homological representations of mapping class groups are a derived version of the mapping class group representations built by Ben-Zvi-Brochier-Jordan. Along the way, we develop several cp-generalizations of concepts and results in quantum topology: We generalize the theory around the central monad, develop more flexible versions of monadic reconstruction and quantum Hamiltonian reduction for factorization homology and prove that the Higman pairing is non-degenerate.
	\end{abstract}

	\normalsize
	\tableofcontents

	\newpage
	\section{Introduction and summary}
	Monoidal categories appearing in quantum topology are generally required to have 
	some form of duality. This comes from the fact that these categories are used as an input for topological constructions in which
	the duality  implements the action of orientation reversal on the objects.
	The most studied and probably strongest form of duality is the \emph{rigid duality}, see \cite{egno} for a textbook reference, that requires every object $X\in\cat{A}$ in a monoidal category $\cat{A}$ to have a left and right dual (we will later be in situations where these canonically coincide). This means that there is an object $X^\vee \in \cat{A}$, the \emph{dual} of $X$, that comes with an evaluation $d_X :X^\vee \otimes X\to I$ and a coevaluation $b_X : I \to X\otimes X^\vee$ subject to the so-called zigzag identities. 
	
	In a framework allowing for linear categories with infinitely many simple objects such as the one laid out by Ben-Zvi-Brochier-Jordan~\cite{bzbj,bzbj2}, it does not make sense to ask \emph{every} object to be rigid. In that situation, one may ask categories to be \emph{compact rigid}, i.e.\ every compact object is dualizable. 
	Similarly, one may ask just every compact projective object to be dualizable. This leads to the much better-behaved notion of \emph{cp-rigidity} in \cite{bjsdualizability} following partially \cite[Appendix~D]{gaitsgory}. This is a \emph{separability condition} on the monoidal category: The product is split as a bimodule map, where `being split' has to be carefully defined using adjoint functors. 
	
	A different weakening can be obtained by applying the theory of cyclic algebras \cite{gk} over the associative and the framed $E_2$-operad to algebras in a symmetric monoidal bicategory of linear categories \cite{cyclic} that, for finite linear categories, leads to the notion of Grothendieck-Verdier duality \cite{bd}, the natural duality to be found on representation categories of vertex operator algebras \cite{alsw}.
	A cyclic structure should be thought of as a topological condition: It is the structure needed to turn incoming labels into outgoing ones while imposing just the conditions dictated by the topology. This structure can then be used for the construction of  
	modular functors \cite{brochierwoike,envas,yeralopen,voaribgraph},
	ansular functors \cite{mwansular} and correlators \cite{microcosm,correlators}. 
	
	The connection between these relaxations of rigid duality is well understood in at least one direction.  Rigidity, compact rigidity and cp-rigidity, when combined with a pivotal structure, are all special cases of cyclic structures, even though one must not approach it too na\"ively and might need additional assumptions: Rigid
	monoidal categories inside categories or linear categories do not produce cyclic structures, simply because categories and linear categories are bad choices for ambient bicategories. Even in the symmetric monoidal bicategory $\Rex$ used in \cite{bzbj}, a compact rigid tensor category is not cyclic. It is actually a cyclic algebra, but in presentable linear categories~\cite{yeralopen}. Moreover, all forms of rigidity are conditions while cyclic structures are not unique \cite{mwcenter}. 
	The precise connection between cp-rigidity and cyclic structures is worked out in Section~\ref{seccycrigidity} as a generalization of 
	results in \cite{bjsdualizability,envas,yeralopen,voaribgraph}. 
	
	While these algebraic preparations are necessary, they are not the main point of this article.
	Instead, we wish to use topological tools to understand the homology of cyclic associative algebras. 
	To this end, let $\cat{A}\in\PrL$ be a monoidal category inside the symmetric monoidal bicategory of presentable linear categories, and suppose that $\cat{A}$ has a cyclic structure, i.e.\ a symmetric non-degenerate pairing $\kappa : \cat{A}\boxtimes \cat{A}\to\Vect$ subject to the compatibilities defined in \cite{cyclic}.
	Then $\cat{A}$ uniquely extends to an \emph{open modular functor} $\Ao$, which is an open categorified two-dimensional topological field theory,
	 by the results in \cite{envas} that rely on the tools developed in \cite{costello,giansiracusa,cyclic}.  
	
	Now let $\Sigma$ be a connected closed surface (for us always smooth and oriented).
	Then unfortunately, we are not allowed to evaluate $\Ao$ on $\Sigma$ because
	 closed surfaces are not a part of the open bordism category.
	But we can evaluate $\Ao$ on the surfaces $\Sigma_n$ obtained by adding $n\ge 1$ unparametrized boundary components, also referred to as \emph{punctures}, to $\Sigma$. 
	The vector space $\Ao(\Sigma_{n})$ comes with an action of the mapping class group $\Map(\Sigma_n)$ of $\Sigma_n$. 
	
	In this situation, there is very little else that we can do, but this changes once we bring in the cp-rigidity condition from before:
	Let us assume that $\cat{A}$ is actually cp-rigid (which as in \cite{bjsdualizability} includes the assumption that $\cat{A}$ has enough compact projective objects) and has a compact unit.  
	The cp-rigidity will have to be defined \emph{in reference to the already existing cyclic structure}. This means roughly that the splitting of the product as a bimodule map through its right adjoint is not by any map, but by the coproduct.
	Then $\cat{A}$ automatically has  a \emph{cp-pivotal structure}, i.e.\ non-unital monoidal isomorphisms $P\cong P^{\vee\vee}$ for compact projective objects in $\cat{A}$. 
	The pairing is then necessarily given by $\kappa(P,Q)=\cat{A}(I,P\otimes Q)$ for $P,Q \in \cp(\cat{A})$, where $\cat{A}(-,-)$ denotes the morphism spaces in $\cat{A}$.

	Under these assumptions, the open modular functor $\Ao$ for $\cat{A}$ extends to an open-closed modular functor sending $\cat{A}$ to the marked interval and the Drinfeld center $Z(\cat{A})$ to the circle (Theorem~\ref{thmsn}). The construction is done by a generalization of the string-net techniques in \cite{sn}. We may now formulate our main result:

	\spaceplease
	
	\begin{reptheorem}{thmmcg}
	Let $\Sigma$ be a connected closed surface and denote by $\Sigma_n$ 
	the surface $\Sigma$ with $n\ge 1$ punctures.
	For any cp-pivotal monoidal category $\cat{A}$ with compact unit, the open-closed modular functor associated to $\cat{A}$ induces a chain complex
	\begin{equation}
		\dots \to \Ao(\Sigma_3) \to  \Ao(\Sigma_2) \to \Ao(\Sigma_1)     
	\end{equation}
	that we denote by $\C_*(\Sigma)$. 
	Its homology $\H_*(\Sigma)$ comes with an action of the mapping class group $\Map(\Sigma)$. 
	\end{reptheorem}
	
	This relies on the
	functoriality of string-nets with respect to embeddings \cite{fsy-sn,sn,fsy-double} and the central monad \cite{daystreet}.
	The action of the mapping class group of the closed surface is induced by the mapping class group representations of punctured surfaces that we have level-wise. In fact, it is not too difficult to see that we have an action of the mapping class group of the surface with one parametrized boundary component on $\C_*(\Sigma)$.
	One then needs to prove that, on homology, the action descends to $\Map(\Sigma)$, a well-known strategy for the construction of homological representations of mapping class groups \cite{svea2}.
	
	In zeroth homology, we find the vector space associated
	to the closed surface $\Sigma$ by the open-closed modular functor built from $\cat{A}$.
	This is a generalization of the Lyubashenko modular functor for $Z(\cat{A})$ \cite{lyubacmp,lyu,lyulex,kl}, with the difference being that the construction of the present article only needs cp-rigidity and no finiteness. 
	The closed part of the open-closed modular functor for $(\cat{A},Z(\cat{A}))$ seems to be the first example of a modular functor defined on all surfaces (not just an open modular functor or one with singularities)
	featuring infinite-dimensional mapping class group representations.

	The higher homologies describe the \emph{Davydov-Yetter homology} of $\cat{A}$ \cite{craneyetterdeform,davydov1,yetter2,yetter1}
	and therefore provide a topological underpinning for this homology theory.
	To state the connection precisely, let us assume
	that $\cat{A}$ is a spherical finite tensor category in the sense of \cite{etingofostrik,eno-d}
	(in particular, this assumes that \emph{all} objects have duals).
	Then the homology $\H_*(\Sigma)$ evaluated at $\Sigma = \mathbb{S}^2$ is by Corollary~\ref{corDY}
	dual to \emph{Davydov-Yetter cohomology} of $\cat{A}$
	(with the monoidal unit as coefficients), the cohomology theory
	controlling the deformations of $\cat{A}$ as a monoidal category.  
	This comparison relies on the  description of Davydov-Yetter cohomology through the central monad given by Gainutdinov, Haferkamp and Schweigert in \cite{ghs}, or alternatively the description through the relative Ext of a resolvent pair \cite{fgs-dy}.
	
	For higher genus surfaces $\Sigma$, we obtain mapping class group representations on the Davydov-Yetter (co)homology of $\cat{A}$ with coefficients in the \emph{moduli algebras} of Alekseev-Grosse-Schomerus~\cite{agsmoduli,asmoduli} and Ben-Zvi-Brochier-Jordan~\cite{bzbj,bzbj2}: 
	If $\cat{A}$ is a unimodular finite ribbon category, the moduli algebra for a surface with genus $g$ and one boundary component is isomorphic to $2g$ tensor copies of the coend $\mathbb{F}=\int^{X\in\cat{A}} X^\vee \otimes X$, see \cite[Section~5]{bzbj} for details; we can understand those as the $g$-fold braided tensor product of the \emph{elliptic double} from \cite{brochierjordane}. 
	The object $\mathbb{F}^{\otimes 2g}$ inherits a half braiding via the quantum moment map.
	Let us denote the resulting object in the Drinfeld center by $\widetilde{\mathbb{F}^{\otimes 2g}}$, see Section~\ref{secribbon2} for details.

	\begin{repcorollary}{coruribbon}
	For a unimodular finite ribbon category $\cat{A}$, the complex $\C_*(\Sigma)$ for a closed genus $g$ surface calculates the dual of the Davydov-Yetter cohomology
	$H^*_\catf{DY}\left(\cat{A};  I , \widetilde{\mathbb{F}^{\otimes 2g}}    \right)$. 
	Consequently, $H^*_\catf{DY}\left(\cat{A};  I , \widetilde{\mathbb{F}^{\otimes 2g}}    \right)$ comes canonically with an action of the mapping class group $\Map(\Sigma)$ of the closed surface of genus $g$.
	For $g=1$, this produces an action of the modular group $\SL(2,\mathbb{Z})$ on the Davydov-Yetter cohomology with the elliptic double as coefficient.
	\end{repcorollary}
	
	The mapping class group action is induced by the action of the mapping class group of $\Sigma$ with one parametrized boundary circle on $\widetilde{\mathbb{F}^{\otimes 2g}}$. In other words, the mapping class group actions in Corollary~\ref{coruribbon} are a derived version of the mapping class group actions in \cite{brochierjordane,bzbj}.
	The fact that they descend to $\Map(\Sigma)$
	really requires Theorem~\ref{thmmcg}.
	
	It is not by accident that the comparison results are restricted to the unimodular finite rigid case: Our construction is  inside $\Pr$, i.e.\ with cocontinuous functors,
	 while Davydov-Yetter cohomology is obtained as a relative derived functor of the hom, a continuous functor. 
	The complex and the homological representations of the mapping class group, however, always exist.

	On the way to our main results, we develop several concepts in quantum topology further 
	and present technically cumbersome generalizations of known results:
	We generalize the main results about the central monad of Day-Street~\cite{daystreet} to the cp-rigid setting in Section~\ref{secfhcenter}.
	In Section~\ref{sechigman}, we prove that the Higman pairing defined in \cite{voaribgraph} as a categorification of the Higman pairing of symmetric Frobenius algebras \cite{broue} is non-degenerate. 
	Section~\ref{secsn} is devoted to the cp-generalization of string-net techniques~\cite{levinwen,kirillovsn,fsy-sn,sn}.  In Section~\ref{secfhmoduli} we discuss generalizations of the reconstruction results for factorization homology from \cite{bzbj,bzbj2}.

	\spaceplease
	
	\vspace*{0.2cm}\textsc{Acknowledgments.}  
	LW thanks Violeta Borges Marques, Max Demirdilek and Christoph Schweigert for helpful comments on this project and possible generalizations  during a visit to Hamburg. For useful discussions on factorization homology and Davydov-Yetter cohomology, we thank Adrien Brochier, 	Matthieu Faitg and Patrick Kinnear.
	LW  gratefully acknowledges support
	by the ANR project CPJ n°ANR-22-CPJ1-0001-01 at the Institut de Mathématiques de Bourgogne (IMB).
	The IMB receives support from the EIPHI Graduate School (ANR-17-EURE-0002).
	
	\vspace*{0.2cm}
	\spaceplease
	\textsc{Statement on AI tool use.}
	For the preparation of this manuscript, we mostly limited AI tool use 
 to  literature searches with the goal of learning about the state of the art and finding additional references, with the exceptions being the following:
 In the proof of Theorem~\ref{thmmcg}, a simplicial homotopy is used
 to show that the mapping class group action descends from the mapping class group of a surface with one boundary component to the mapping class group of the closed surface, similarly to the strategy in \cite{svea2}. We developed a geometric intuition behind this simplicial homotopy in the string-net picture, but had help from Claude for the implementation of the idea. The current version of the argument was written by us drawing from iterated conversations with Claude.
  There was a further approach / research direction based on semisimplicial group actions that was initially explored with the assistance of AI, but we ultimately decided to not develop it in this manuscript, see Remark~\ref{remsemisimplicial} for a more detailed comment that may guide the interested reader.
In the final stages, we ran checks using Claude. This included comments on formal aspects (language, numbering etc.), mathematical arguments, but also feedback on readability. The comments received were reviewed, and changes were implemented by hand as we saw fit.

	\needspace{10\baselineskip}
	
	\section{Preliminaries on cp-rigid categories\label{secsepalg}}
	We denote by $\PrL$ the symmetric monoidal bicategory 
	of presentable linear categories over an algebraically closed field $k$
	that we fix throughout, cocontinuous functors and linear natural transformations, with the monoidal product being the Deligne-Kelly tensor product, see \cite[Section~3]{bzbj} for more background.  
	For a category $\cat{A} \in \PrL$, an object $P\in\cat{A}$ is called \emph{compact projective} if the hom functor $\cat{A}(P,-):\cat{A}\to\Vect$ is cocontinuous, i.e.\ colimit-preserving. If every object in $\cat{A}$ is the colimit of compact projective objects, one says that $\cat{A}$ has enough compact projective objects. An object $X \in \cat{A}$ is called \emph{compact} if the functor $\cat{A}(X,-)$ preserves filtered colimits.

	A monoidal category $\cat{A}$ with enough compact projective objects in $\PrL$ is called \emph{cp-rigid} \cite[Section~1.2]{bjsdualizability}
	if all compact projective objects have left and right duals (for duals, we use the conventions in \cite[Section~2.10]{egno}).
	This condition is fulfilled
	if and only if the right adjoint $\rho :\cat{A}\to\cat{A}\boxtimes \cat{A}$ to the monoidal product is cocontinuous and if the lax bimodule structure that it inherits from the strong bimodule functor $\otimes$ is actually strong \cite[Definition-Proposition 4.1]{bjsdualizability}. This is one of the conditions mentioned in  \cite[Definition~D.1.1]{gaitsgory}.
	
	The following fact is well known. We could not find a literature reference stating it in exactly this form, but the key arguments just generalize the classical ones in \cite{etingofostrik} to the setting in \cite{bjsdualizability}, see also \cite{brownhaioun}.

		\begin{lemma}\label{lemmacp}
			Let $\cat{A}$ be a cp-rigid category in $\PrL$ with 
			compact unit. 
			If $P\in \cat{A}$ is compact projective and $X \in \cat{A}$ is compact, 
			then $P^\vee$ and 
			${}^\vee P$ are compact projective while $X\otimes P$ and $P\otimes X$ are compact and even compact projective if $X$ is dualizable.
		\end{lemma}

		\begin{proof}
			We use the isomorphisms $\cat{A}(X\otimes P,-)\cong \cat{A}(X, -\otimes P^\vee)$ and $\cat{A}(P\otimes X,-)\cong \cat{A}(X,{}^\vee P \otimes-)$  
			to see that $X\otimes P$ and $P\otimes X$ are compact.
			If $X$ is even dualizable, the isomorphism
			$\cat{A}(X\otimes P,-)\cong \cat{A}(P,{}^\vee X \otimes -)$ shows that $X\otimes P$ is compact projective.
			The object $P\otimes X$ is treated similarly.
			
			Moreover, $\cat{A}(P^\vee,-)\cong \cat{A}(I,P\otimes -)$ preserves filtered colimits because $I$ is compact, which means that $P^\vee$ is compact.
			Actually, $P^\vee$ is also projective (we thank Benjamin Ha\"ioun for pointing out to us an easy way to see it):
			The epimorphism $P^\vee \otimes P \otimes P^\vee \ra{d_P \otimes \id_{P^\vee}} P^\vee$ is split by $P^\vee \ra{\id_{P^\vee} \otimes b_P } P^\vee \otimes P \otimes P^\vee$ (here $d_P$ is the evaluation; $b_P$ is the coevaluation), thereby exhibiting $P^\vee$ as a direct summand  of $P^\vee \otimes P \otimes P^\vee$.
			But $P^\vee \otimes P \otimes P^\vee$ is compact projective by what was already proven since $P^\vee$ is dualizable.
			This implies that 
			$P^\vee$, being a direct summand of a projective object, is projective.
			This concludes the proof that $P^\vee$ is compact projective. By the same arguments, ${}^\vee P$ is also compact projective.
		\end{proof}

	\begin{lemma}\label{lemmacpadj}
		Let $\cat{A}$ be a cp-rigid category in $\PrL$ with
		compact unit. 
		The right adjoint $\rho :\cat{A}\to\cat{A}\boxtimes \cat{A}$ to the monoidal product $\otimes : \cat{A}\boxtimes\cat{A}\to \cat{A}$
		 is given by
			\begin{align}
				\rho(X)= \int^{P\in\cp (\cat{A})} P^\vee \boxtimes P \otimes X \quad \text{for}\quad X \in \cat{A} \  .
			\end{align}
	\end{lemma}
	
	\begin{proof}
		We will first show
		\begin{align}
			(\cat{A}\boxtimes\cat{A})(P\boxtimes Q,\rho(X)) \cong \cat{A}(P\otimes Q,X) \quad \text{for} \quad P,Q \in \mathsf{cp}(\cat{A}) \quad \text{and}\quad  X \in \cat{A} \ . \label{eqnadjointcp}
		\end{align}
		Indeed, we have
		\begin{align}
			(\cat{A}\boxtimes\cat{A})(P\boxtimes Q,\rho(X)) &\cong (\cat{A}\boxtimes\cat{A})\left(P\boxtimes Q, \int^{R\in\cp (\cat{A})} R^\vee \boxtimes R \otimes X\right) \\ 
			&\cong \int^{R \in \mathsf{cp}(\cat{A})}(\cat{A}\boxtimes\cat{A})(P\boxtimes Q, R^\vee \boxtimes R \otimes X) \\ 
			&\cong \int^{R \in \mathsf{cp}(\cat{A})} \cat{A}(P,R^\vee)\otimes \cat{A}(Q,R \otimes X) \\ 
			&\cong  \int^{R \in \mathsf{cp}(\cat{A})} \cat{A}(R,{}^\vee P)\otimes \cat{A}(Q,R \otimes X) \\
			&\cong \cat{A}(Q, {}^\vee P \otimes X) \qquad \text{(by the Yoneda Lemma and ${}^\vee P \in \mathsf{cp}(\cat{A})$, see Lemma~\ref{lemmacp})}\\
			&\cong \cat{A}(P\otimes Q, X) \ .
		\end{align}
		The category $\cat{A} \boxtimes \cat{A}$ is generated by pure tensors of the form $P \boxtimes Q$, where $P$ and $Q$ are compact projective, see e.g.\ \cite[Corollary 2.10]{bjsdualizability}. In particular, every object $Y$ of $\cat{A} \boxtimes \cat{A}$ can be expressed as a colimit of a diagram that consists of pure tensors of compact projective objects $P_j \boxtimes Q_j$. 
		Both sides of \eqref{eqnadjointcp} take colimits in $P$ and $Q$ to limits of morphism spaces. 
	Therefore, we arrive at isomorphisms
		\begin{align}
			(\cat{A}\boxtimes\cat{A})(Y,\rho(X)) \cong \cat{A}(\otimes(Y),X) \ \quad \text{for} \quad X \in \cat{A} \quad \text{and}\quad Y \in \cat{A}\boxtimes \cat{A} 
		\end{align}
		making $\rho$ the right adjoint of $\otimes$. 
	\end{proof}
	
	\section{Cyclic structures and rigidity\label{seccycrigidity}}
	In this section, we describe the connection between cp-rigidity and cyclic algebras. We recall that a cyclic algebra is an operadic algebra over a cyclic operad in the sense of \cite{gk}, see \cite[Section 2]{cyclic} for the definition that applies in our bicategorical  setting, but we will also recall the main points here. 
	 
	A cyclic associative algebra $\cat{A}$ in the symmetric monoidal bicategory
	$\PrL$ is equipped with a monoidal structure and with a cocontinuous pairing $\kappa:\cat{A} \boxtimes \cat{A} \to \Vect$ that is \emph{non-degenerate} in the sense that there exists a cocontinuous copairing $\Delta:\Vect \to \cat{A} \boxtimes \cat{A}$ such that the usual zigzag identities are satisfied up to isomorphism. Moreover, the pairing $\kappa$ is required to be \emph{symmetric}, i.e.\ equipped with isomorphisms $\psi_{X,Y}:\kappa(X,Y) \cong \kappa(Y,X)$, natural in $X,Y \in \cat{A}$, that square to the identity. The copairing
	can be identified with an object in $\cat{A} \boxtimes \cat{A}$ that we also denote by $\Delta$ by abuse of notation. It is sometimes referred to as the \emph{coevaluation object}.
	It is convenient to use the Sweedler notation $\Delta = \Delta'\boxtimes\Delta''$ for the coevaluation object~\cite[Remark 2.25]{cyclic}. Note that this notation does not imply that $\Delta$ is a `pure tensor'.
	There are compatibility conditions required for the monoidal structure and the pairing for which we refer to \cite[Section~4]{cyclic}.
	These ensure that a cyclic associative 
	algebra is equivalent to a $\Pr$-valued cyclic algebra
	 over the topological operad of disks with marked intervals in their boundary, see also \cite{envas} for more context.

	The following definition connects different 
	concepts appearing in
	\cite[Definition~D.1.1]{gaitsgory}, \cite[Definition-Proposition 1.3]{bjsdualizability}
	and \cite[Section~4]{cyclic}. Essentially, it will be a version of cp-rigidity, but adapted to cyclic structures. We explain the precise connection after the definition.

	Let us first discuss the setup: For a monoidal category $\cat{A}\in\PrL$, we equip  $\cat{A}\boxtimes\cat{A}$ with its regular bimodule structure, i.e.\ left $\cat{A}$-action through left multiplication on the first factor and right $\cat{A}$-action through right multiplication on the second factor, and equip the monoidal product $\otimes : \cat{A}\boxtimes\cat{A}\to\cat{A}$ with its usual structure as a strong bimodule map. If $\cat{A}$ is a cyclic associative algebra, we equip the coproduct $\delta : \cat{A}\to\cat{A}\boxtimes \cat{A}$ obtained from $\otimes$ via the cyclic structure with the induced strong bimodule structure, see \cite[Section~3]{envas}.

	\begin{definition} \label{defsep}
		A \emph{cp-rigid cyclic associative algebra} $\cat{A}$ in $\PrL$ 
		 satisfies the following conditions and is equipped with the following structure:
		\begin{pnum}
			\item The underlying category $\cat{A}\in\PrL$ has enough compact projective objects.

			\item The unit $I$ of $\cat{A}$ is compact.\label{itemcomp}
			\item 
			We ask $\cat{A}$ to come with the data of an adjunction $\otimes \dashv \delta$ between 
			the monoidal product $\otimes : \cat{A}\boxtimes\cat{A}\to\cat{A}$ and coproduct $\delta : \cat{A}\to\cat{A}\boxtimes \cat{A}$  such that the strong bimodule structure of $\delta$ agrees with the a priori lax bimodule structure inherited from the adjunction. \label{sepiv}
		\end{pnum}
	A \emph{cp-rigid cyclic framed $E_2$-algebra} in $\PrL$ is a cyclic framed $E_2$-algebra in $\PrL$ whose underlying cyclic associative algebra is cp-rigid.
	\end{definition}

For more background on cyclic framed $E_2$-algebras, we refer to \cite[Section~5]{cyclic}. Essentially, this is a cyclic associative algebra, but with compatible braiding and balancing.

Note that the above definition expresses what it means to be cp-rigid \emph{as a cyclic associative algebra}. This is different from being cyclic associative with cp-rigid monoidal structure.
In point~\ref{sepiv}, both structures interact. Moreover, we choose to include the compactness assumption on the unit.
This is a weakening of a condition originally included in \cite{gaitsgory}, but omitted in \cite{bjsdualizability}, see Remark~\ref{remunitcp}.

	\begin{remark}\label{remcprigid}
		By what was recalled from \cite{bjsdualizability} above and the explanations in \cite[Section~3]{envas}, 
		\ref{sepiv} says that $\cat{A}$ is cp-rigid with the right adjoint of the monoidal product being the coproduct $\delta$ of the cyclic associative algebra.
		In that case, the cocontinuity of the right adjoint is automatic because $\delta$ is cocontinuous, and the lax bimodule structure inherited from the adjunction is strong because we ask it to agree with the strong bimodule structure of $\delta$. 
		The assumption also ensures that $\otimes \dashv \delta$ is an adjunction in the bicategory of $\cat{A}$-bimodules.
	\end{remark}

\begin{lemma}\label{lemmaDelta}
	Let $\cat{A}$ be a cp-rigid cyclic associative algebra in $\PrL$. 
	The non-degenerate symmetric pairing
		$\kappa : \cat{A}\boxtimes \cat{A} \to\Vect$ is determined by $\kappa(P,Q) = \cat{A}(I,P\otimes Q)$ for compact projective objects $P,Q \in \cp( \cat{A})$.
	The coevaluation object of $\cat{A}$ is given by $\Delta = \int^{P\in \cp (\cat{A})} P^\vee \boxtimes P$.
\end{lemma}

\begin{proof}
	By construction the coevaluation object $\Delta$ is given by the value of the coproduct on the monoidal unit, i.e.\ $\Delta = \delta (I)$. Since $\otimes \dashv \delta$, the formula for $\Delta$ follows from Lemma~\ref{lemmacpadj}.
	Next recall that $\kappa$ and $\Delta$ are equivalent pieces of information; they determine each other \cite[Section~2.2]{cyclic}.
	It remains to verify that the $\kappa$ described above is the pairing that belongs to $\Delta$ in the sense that it satisfies the zigzag identities up to isomorphism, which can be done via the same calculation as in \cite[Proposition~3.2]{yeralopen}. 
	\end{proof}

	\begin{remark}\label{remunitcp}
		Let us comment on condition~\ref{itemcomp} in Definition~\ref{defsep}.
		By Lemma~\ref{lemmaDelta} the counit $\varepsilon=\kappa(I,-) : \cat{A}\to \Vect$ of a cp-rigid cyclic associative algebra $\cat{A}$ is determined by $\varepsilon(P)=\cat{A}(I,P)$ for $P\in \cp(\cat{A})$.  
		This means 
		\begin{align}
			\cat{A}(V\otimes I ,  P   ) \cong \Hom_k(V,\cat{A}(I,P))\cong \Hom_k(V,\varepsilon(P)) \label{eqnisoadjeps}
		\end{align}
		for $P\in \cp(\cat{A})$ and $V\in\Vect$. 
		This does not imply that the unit functor $\Vect \to \cat{A}$ sending $V$ to $V\otimes I$ is left adjoint to $\varepsilon$. In fact, set $V=k$. Then
		\eqref{eqnisoadjeps} tells us $\cat{A}(I,P)\cong \varepsilon(P)$, but this does not extend to arbitrary objects in $\cat{A}$ because $\cat{A}(I,-)$ is continuous, but not cocontinuous (unless the unit is compact projective, which  we generally do not want), while $\varepsilon$ is cocontinuous. 
		In other words, we do not require the third condition in \cite[Definition~D.1.1]{gaitsgory} that asks the unit to be left adjoint to the counit. We do, however, include  the weaker requirement that $I$ is compact.
	\end{remark}

	The following result connects cp-rigid cyclic associative algebras and pivotal structures. Recall that for a cp-rigid category, one may define the notion of a \emph{cp-pivotal structure} as a non-unital monoidal isomorphism $P \cong P^{\vee \vee}$ on compact projective objects. For this definition to make sense, one uses that the monoidal product sends a pair of compact projective objects to a compact projective object. 
	Note that thanks to the cp-pivotal structure, the left and right duals of compact projective objects agree.

	\begin{proposition}\label{propcyclassoc}
	Let $\cat{A}$ be a cp-rigid cyclic associative algebra in $\PrL$. Then $\cat{A}$ is equipped with a cp-pivotal structure. Conversely, any cp-pivotal monoidal category in $\PrL$ with compact unit naturally inherits the structure of a cp-rigid cyclic associative algebra in $\PrL$.
\end{proposition}

\begin{proof}
	Let us show that for a cp-rigid cyclic associative algebra $\cat{A}$ we have 
	a (non-unital) monoidal natural isomorphism $P \cong P^{\vee \vee}$ for $P \in \mathsf{cp(\cat{A})}$; this is analogous to the proof of \cite[Proposition 3.1]{envas}. We recall that $\cat{A}$ has a pairing $\kappa: \cat{A} \boxtimes \cat{A} \to \Vect$ that is symmetric in the sense that we have a natural isomorphism $\psi_{X,Y}: \kappa(X,Y) \cong \kappa(Y,X)$ such that $\psi_{X,Y}^{-1} = \psi_{Y,X}$. Moreover, by the coherence condition \cite[Definition 4.1 (H1)]{cyclic} on the cyclic associative structure of $\cat{A}$, we have the cocycle condition $\psi_{X\otimes Y,Z} \circ \psi_{Y\otimes Z,X} \circ \psi_{Z\otimes X,Y} = \id$, or equivalently, $\psi_{Y, Z\otimes X} \circ \psi_{X, Y \otimes Z} = \psi_{X \otimes Y, Z}$. Since $\kappa(P,Q) = \cat{A}(I,P \otimes Q)$ on compact projective objects $P,Q \in \mathsf{cp}(\cat{A})$, the symmetry of $\kappa$ induces isomorphisms $\psi_{P,Q}:\cat{A}(P^\vee,Q) \cong \cat{A}({}^\vee P,Q)$, which gives a natural isomorphism $f_P:{}^\vee P \cong P^\vee$ by the Yoneda Lemma. By means of the cocycle condition, we see that  the isomorphism 
	\begin{align}
		{}^\vee(P\otimes Q) \cong {}^\vee Q \otimes {}^\vee P \xrightarrow{f_Q \otimes f_P} Q^\vee \otimes P^\vee \cong (P\otimes Q)^\vee
	\end{align} agrees with $f_{P \otimes Q}$. In this way, $f$ is a pivotal structure in $\mathsf{cp}(\cat{A})$.
	
	Conversely, let us assume that $\cat{A}$ is a cp-pivotal monoidal category in $\PrL$ with a compact unit. 
	We will first show that the associative algebra $\cat{A}$ can be equipped with a cyclic structure. By \cite[Definition 4.1]{cyclic}, this amounts to a symmetric non-degenerate pairing $\kappa: \cat{A} \boxtimes \cat{A} \to \Vect$ and a natural isomorphism $\gamma_{X,Y}:\kappa(I, X \otimes Y) \cong \kappa(X,Y)$ that are subject to coherence conditions in \cite[Definition 4.1 (H1) \& (H2)]{cyclic}. 
	We define $\kappa(P,Q) = \cat{A}(I, P \otimes Q)$ on compact projective objects $P,Q \in \mathsf{cp}(\cat{A})$ and cocontinuously extend it. 
	We have $\kappa(I,P)=\cat{A}(I,P)$ for $P\in\cp(\cat{A})$, which leads to the natural isomorphism $\gamma$ that automatically satisfies the condition in \cite[Definition 4.1 (H2)]{cyclic}. 
	The pairing $\kappa$ is non-degenerate and the coevaluation object $\Delta \in \cat{A} \boxtimes \cat{A}$ is given by the coend $\int^{P \in \mathsf{cp}(\cat{A})} P^\vee \boxtimes P$ by Lemma~\ref{lemmaDelta}. 
	The natural isomorphism $P \cong P^{\vee \vee}$ given by the cp-pivotal structure of $\cat{A}$ induces the symmetry isomorphisms $\psi_{X,Y}:\kappa(X,Y) \cong \kappa(Y,X)$, first on compact projective objects, but then also all objects after cocontinuous extension. These isomorphisms satisfy the condition in \cite[Definition 4.1 (H1)]{cyclic} because $P \cong P^{\vee \vee}$ is monoidal. Consequently, $\cat{A}$ is a cyclic associative algebra in $\PrL$. The coproduct $\delta$ of $\cat{A}$ is given by $X \mapsto \Delta' \boxtimes \Delta''\otimes X = \int^{P \in \mathsf{cp}(\cat{A})}P^\vee \boxtimes P \otimes X$. Hence, by Lemma \ref{lemmacpadj}, the coproduct is the right adjoint of the monoidal product. Moreover, one observes that the bimodule structure on the coproduct given by the cyclic associative structure is the same as the one induced by the adjunction, hence $\cat{A}$ is a cp-rigid cyclic associative algebra.
\end{proof}

Similarly, we also relate cp-rigid cyclic framed $E_2$-algebras with ribbon structures. Recall that a \emph{cp-ribbon} category $\cat{A}$ in $\PrL$ is a cp-rigid balanced braided monoidal category such that the balancing $\theta$ is compatible with the duals on compact projective objects, i.e.\ we have $\theta_{P^\vee} = \theta_P^\vee$ for $P \in \mathsf{cp}(\cat{A})$. We note that, by the usual arguments, a cp-ribbon category inherits a cp-pivotal structure that is given by using the balancing and the braiding.

\begin{proposition}\label{propcpribbon}
	Let $\cat{A}$ be a cp-rigid  cyclic framed $E_2$-algebra in $\PrL$.  
	Then the balancing $\theta$ of $\cat{A}$ satisfies $\theta_{P^\vee} = \theta_P^\vee$ for all compact projective objects $P\in \mathsf{cp}(\cat{A})$, and $\cat{A}$ is a cp-ribbon category.
	Conversely, any cp-ribbon category in $\PrL$ with compact unit 
	naturally inherits the structure of a cp-rigid cyclic framed $E_2$-algebra in $\PrL$.
\end{proposition}

\begin{proof}
	Recall that $\kappa(P,Q) = \cat{A}(I, P \otimes Q) \cong \cat{A}(P^\vee , Q)$ on compact projective objects $P,Q$. Since $\cat{A}$ is a cyclic framed $E_2$-algebra, by \cite[Definition 5.4 (PB)]{cyclic}, the natural isomorphisms $\cat{A}(P^\vee , Q) \cong \cat{A}(P^\vee , Q)$ induced by $\theta \otimes \id$ and $\id \otimes \theta$ coincide. For $Q = P^\vee$, this gives $\theta_{P^\vee} = \theta_P^\vee$.
	This makes $\cat{A}$ cp-ribbon.
	
	Conversely, let $\cat{A}$ be a cp-ribbon category in $\PrL$ with compact unit. We define a cocontinuous pairing $\kappa:\cat{A} \boxtimes \cat{A}\to\Vect$ given by $(P,Q) \mapsto \cat{A}(I,P \otimes Q)$ on compact projective objects $P,Q$. By the proof of \cite[Proposition 3.2]{yeralopen}, this gives a cyclic framed $E_2$-algebra structure on $\cat{A}$. The underlying cyclic associative structure is given by the cp-pivotal structure that $\cat{A}$ inherits. In particular, by Proposition~\ref{propcyclassoc}, this cyclic associative structure is cp-rigid.
\end{proof}

		\begin{remark}
		In finite categories in the sense of \cite{etingofostrik}, cyclic associative algebras and cyclic framed $E_2$-algebras are by \cite{cyclic} equivalent to pivotal Grothendieck-Verdier categories and ribbon Grothendieck-Verdier categories, respectively, as defined in \cite{bd}. One might think that asking for such a cyclic algebra to be p-rigid (this means that the projective objects are rigid; equivalently, we can ask its ind completion to be cp-rigid) would tell us that the Grothendieck-Verdier duality coincides with the rigid duality, but this is wrong: The pairing from Lemma~\ref{lemmaDelta} that we necessarily end up with leads to the dualizing object $\alpha^{-1}$, the inverse of the distinguished invertible object from \cite{eno-d}, by exactly the same calculations as in \cite{mwskein}.
	\end{remark}
In the following, we give examples of cp-rigid
 cyclic associative and cyclic framed $E_2$-algebras of different origin, as well as some examples that are not cp-rigid.
 
	\begin{example}
		In the article \cite{voaribgraph},
		 we explain how vertex operator
		algebras produce
		cyclic framed $E_2$-algebras. Obviously, this includes the case in which
		the vertex operator algebra produces a fusion or finite tensor category as its category of modules, but also the infinite rigid case considered in \cite{yeralopen}, with the $\beta\gamma$-ghosts \cite{ghost} as an example. 
		All of these example classes are cp-rigid. But generally vertex operator algebras do not produce rigid representation categories. In the $C_2$-cofinite situation, they produce ribbon Grothendieck-Verdier categories thanks to \cite{alsw} and hence cyclic framed $E_2$-algebras.
		For example, the triplet $\cat{W}_{2,3}$ \cite{grw,grw-proc}
		has a non-exact monoidal product and hence cannot be rigid. It is not cp-rigid either: Examples of non-dualizable compact projective objects are known \cite[Section~4.1]{grw-proc}.
	\end{example}

\begin{example}
	We thank Adrien Brochier for suggesting the following example:
	Let $H$ be a pivotal Hopf algebra over $k$, see \cite{kassel} for more background. The category $H\catf{-mod}$ of left modules of $H$ is dualizable in $\PrL$ with the dual given by the category $H^\op\catf{-mod}$ of left modules of the opposite algebra $H^{\mathsf{op}}$,
	 or equivalently the category of right $H$-modules,
	 see e.g.~\cite[Theorem~1.2]{bcjf}. The inverse of the antipode $S$ of $H$, which is an anti-algebra isomorphism, gives an equivalence $H\catf{-mod} \simeq H^\mathsf{op}\catf{-mod}$. The corresponding non-degenerate pairing on $H\catf{-mod}$ sends a pair $V,W$ of left $H$-modules to the relative tensor product ${S^{-1}}^*V \otimes_H W$, where the left $H$-module structure is turned into a right module structure by pulling back along the inverse of the antipode. The pivot of $H$ induces isomorphisms ${S^{-1}}^*V \otimes_H W \cong {S^{-1}}^*W \otimes_H V$ that square to the identity. In this way, $H\catf{-mod}$ becomes a cyclic associative algebra in $\PrL$
	 whose monoidal product is as usual
	induced by the monoidal product over $k$ and coproduct; in particular, the monoidal product is exact.
	If $H$ is finite-dimensional and if we take finite-dimensional modules, this produces the standard example of a pivotal  finite tensor category \cite{etingofostrik,egno}. Generally, however, this category is not even cp-rigid:
	The forgetful functor $U: H\catf{-mod}\to\Vect$ is monoidal and hence preserves dualizable objects, which implies that no object in $H\catf{-mod}$ whose underlying vector space is infinite-dimensional can be dualizable.
	That means that if $H$ is infinite-dimensional, then $H\catf{-mod}$ is not cp-rigid because $H$ is compact projective thanks to $\Hom_H(H,-)=U$, but not dualizable. 
	\end{example}

	\section{Monadic reconstruction  in a cp-rigid setting}
	In \cite{bzbj} Ben-Zvi-Brochier-Jordan adapt the classical
	Barr-Beck reconstruction techniques to adjunctions encountered in quantum algebra to calculate factorization homology.
	Their results apply in a setting in which all compact objects are rigid. In some instances, the reconstruction techniques are also used in a cp-rigid setting in \cite{bjsdualizability}. 
	We develop here the monadic reconstruction strategies systematically in a cp-rigid setting for later reference.
	The cp-rigid generalization comes with some technical subtleties, but is relatively straightforward. We did not find these results at this level of generality in this  form, but we are aware that many of the ingredients are likely to be well known to experts.
	
We begin with a generalization of  the techniques in \cite[Section~4.1]{bzbj}:
		\begin{proposition}\label{propreconstruction}
		Consider a cocontinuous functor $L:\cat{C}\to\cat{D}$ with $\cat{C},\cat{D} \in\PrL$, where $\cat{C}$ has enough compact projective objects. Suppose that the right adjoint $R: \cat{D}\to\cat{C}$ is cocontinuous and that the objects $LP$ with $P\in\cp (\cat{C})$ generate $\cat{D}$ under colimits.
		Then the adjunction $L\dashv R$ is monadic, i.e.\ the functor
		$\cat{D}\ra{\simeq} \cat{C}^T$ 
		from $\cat{D}$ to the Eilenberg-Moore category $\cat{C}^T$ of algebras over 
		 the monad $T=RL$ sending $Y \in \cat{D}$ to $RY$ together with the $T$-algebra structure map $TRY\to RY$ induced by the counit of $L\dashv R$ is an equivalence.
		Moreover, in this situation, all objects $LP \in \cat{D}$ with $P\in\cp(\cat{C})$ are compact projective.
	\end{proposition}
	
	\begin{proof}
		The objects $LP$ for $P\in\cp(\cat{C})$ satisfy $\cat{D}(LP,-)\cong \cat{C}(P,R-)$. The cocontinuity of $R$ implies that the $LP$ are compact projective, so they are compact projective generators for $\cat{D}$. This means that both $\cat{C}$ and $\cat{D}$ have enough compact projective objects. In particular, they are abelian.

		Next assume $RY=0$ for some $Y\in \cat{D}$. This implies that all maps $LP \to Y$ are zero,
		 which means $Y=0$. 
		Thanks to \cite[Lemma 4.3]{bzbj}, this makes $R$ conservative.
		Now it follows from the classical Barr-Beck Theorem \cite[Chapter~VI.7, Theorem~1]{maclane} that $L\dashv R$ is monadic.
	\end{proof}

	A useful variant of the above result is the following:
	
	\begin{corollary}\label{correconstruction}
		Consider a cocontinuous functor $L:\cat{C}\to\cat{D}$ with $\cat{C},\cat{D} \in\PrL$, where $\cat{C}$ has enough compact projective objects. Suppose that the objects $LP$ with $P\in\cp (\cat{C})$ are compact projective and generate $\cat{D}$ under colimits.
		Then the adjunction $L\dashv R$, with $R:\cat{D}\to\cat{C}$ being the right adjoint of $L$,
		is monadic.
	\end{corollary}
	
	\begin{proof}
		For $P\in\cp(\cat{C})$, one deduces natural isomorphisms \begin{align}
			\cat{C}\left(P,R \left(  \colimsub{i\in\mathcal{I}} X_i\right)  \right)\cong 
			\cat{D}\left(LP,  \colimsub{i\in\mathcal{I}} X_i  \right)\cong  \colimsub{i\in\mathcal{I}} \cat{D}\left(LP,   X_i  \right)\cong 
			\cat{C}\left(P,\colimsub{i\in \mathcal{I}    }         R X_i      \right)
		\end{align} for every $\cat{I}$-indexed diagram $X$ in $\cat{D}$ using the fact that $LP$ is compact projective. Since $\cat{C}$ has enough compact projective objects, this is enough to conclude that $R$ is cocontinuous.
		But this means that the hypotheses of Proposition~\ref{propreconstruction} are already satisfied.
	\end{proof}

	Suppose that $\cat{M}\in\PrL$ is a right module category over a monoidal category $\cat{A} \in\PrL$
	(one treats left module categories analogously). 
	Denote by $ - \actl - : \cat{M}\boxtimes\cat{A}\to \cat{M}$ the action.
	It is implicit that this is an action \emph{inside} $\PrL$, i.e.\ the action functor is cocontinuous.
	 The right adjoint $\HOM_\cat{M}(M,-) : \cat{M}\to\cat{A}$
	 of $M \actr - : \cat{A}\to \cat{M}$ for some $M\in\cat{M}$ is also functorial in $M$ and gives us the internal hom $\HOM_\cat{M}(-,-):\cat{M}^\op\boxtimes\cat{M}\to\cat{A}$. 
	Following \cite{ostrik03,dsps,bzbj}, we call an object $M \in \cat{M}$ an \emph{$\cat{A}$-generator} if $\HOM_\cat{M}(M,-)$ is faithful,
	\emph{$\cat{A}$-projective} if $\HOM_\cat{M}(M,-)$ is cocontinuous and an
	\emph{$\cat{A}$-progenerator} if $\HOM_\cat{M}(M,-)$ is both faithful and cocontinuous.

	The following is a generalization of \cite[Lemma 2.10]{dss}:
	
	\begin{lemma}\label{lemmacplax}
		Let $\cat{M} , \cat{N} \in \PrL$ be module categories over a cp-rigid tensor category $\cat{A} \in \PrL$, with the action being cocontinuous.
		Then for any cocontinuous functor $F:\cat{M}\to \cat{N}$, any lax $\cat{A}$-module structure is automatically strong.
	\end{lemma}

In the situation of \cite{dss}, $\cat{A}$ is actually rigid. In that case, one does not need the cocontinuity of $F$.
	
	\begin{proof}
	We prove the statement for right modules; it holds for left modules as well.
		For a compact projective object $P\in\cp(\cat{A})$ and $M\in\cat{M}$, the structure map
		$\varphi_{M,P} :  FM \actr P \to F( M \actr P )$ has the inverse, namely the one constructed via the coevaluation $\widetilde b_P:I\to {}^\vee P \otimes P$ and the evaluation 
		$\widetilde d _P: P\otimes {}^\vee P \to I$:
		\begin{align}
			F(M \actr P) &\ra{F(M \actr P) \actr \widetilde b_P } F(M \actr P) \actr ( {}^\vee P \otimes P)  \cong 
		(	F(M \actr P) \actr  {}^\vee P) \actr P
			\\& \ra{\varphi_{M\actr P,{}^\vee P} \actr P} (	F(M \actr (P\otimes   {}^\vee P))) \actr P \\& \ra{F(M \actr \widetilde d_P     )} FM\actr P 				\end{align}
		The proof that this is indeed an inverse repeats the argument from \cite[Lemma 2.10]{dss}.
		
		A general object $X\in\cat{A}$ can be written as a colimit of an $\cat{I}$-indexed diagram $\cat{I}\ni i \mapsto P_i$ of compact projective objects. 
		Under the isomorphisms
		\begin{align}
		 FM\actr X=	  FM \actr \left(    \colimsub{i\in\cat{I}} P_i\right)  \cong
		  \colimsub{i\in\cat{I}} \left(    FM\actr P_i\right)
		\end{align}
		and 
		\begin{align} F \left(   M\actr X              \right)= F \left(  M \actr \left( \colimsub{i\in\cat{I}} P_i\right)   \right) \cong \colimsub{i\in\cat{I}}     F\left(M\actr P_i \right)
		\end{align}
		obtained from the fact that $F$ and $\actr$ are cocontinuous, the
		 structure map $\varphi_{M,X} : FM\actr X
		\to F(M\actr X)$ is, thanks to the naturality of $\varphi$, induced by the morphisms $\varphi_{M,P_i}$, which are all isomorphisms by what we have already proved. 
		But then $\varphi_{M,X}$ is an isomorphism as well.
	\end{proof}
	
	The following is a partial generalization of \cite[Proposition 3.11]{bzbj}:
	
	\begin{corollary}\label{corollarycplax}
		Let $\cat{A}\in\PrL$ be a cp-rigid tensor category
		 acting on $\cat{M}\in \PrL$.
		Then for any $\cat{A}$-projective $M\in \cat{M}$, the lax module structure on $\HOM_\cat{M}(M,-)$ is strong.
	\end{corollary}

	\begin{proof}
		The functor
		$\HOM_\cat{M}(M,-) : \cat{M}\to\cat{A}$, being the right adjoint of a strong module functor, has a lax module structure by
		\cite[Lemma 2.11]{dss}.
		By assumption $\HOM_\cat{M}(M,-)$ is cocontinuous, so we can apply Lemma~\ref{lemmacplax}.
		\end{proof}
	
	We can now state
	the monadicity result for module categories. It is proved in \cite[Theorem~7.10.1]{egno} in the finite rigid case
	and in \cite[Theorem 4.6]{bzbj} in the compact rigid case.

	\begin{theorem}[Monadicity Theorem for module categories]\label{thmmonadicity}
		Let $\cat{M} \in \PrL$ be a right module category with enough compact projective objects over a cp-rigid tensor category $\cat{A}$. Let $M\in\cat{M}$ be an $\cat{A}$-progenerator. 
		Then the functor
		$\HOM_\cat{M}(M,-)$ induces an equivalence
		\begin{align}
			\cat{M} \ra{\simeq} \END_\cat{M}(M)\catf{-mod}_\cat{A}
			\end{align} of right $\cat{A}$-module categories.
		\end{theorem}
	
	\begin{proof}
		The right adjoint of the 
		adjunction $M \actr - \dashv  \HOM_\cat{M}(M,-)$ is by assumption cocontinuous.
		Moreover, the right adjoint is assumed to be faithful, so $\HOM_\cat{M}(M,N)=0$ implies $N=0$, which makes $\HOM_\cat{M}(M,-)$ conservative by \cite[Lemma 4.3]{bzbj}.
		We again use the Barr-Beck Theorem \cite[Chapter~VI.7, Theorem~1]{maclane} to see that the adjunction is monadic.
		This means that $\cat{M}$ is equivalent to algebras over the monad on $\cat{A}$ sending $X\in\cat{A}$ to $\HOM_\cat{M}(M,M\actr X)$. 
		Now the statement follows from the fact that the lax module structure on $\HOM_\cat{M}(M,-)$ is strong by Corollary~\ref{corollarycplax}.
		\end{proof}
	
	\section{Factorization homology on the circle, Drinfeld center and the central monad\label{secfhcenter}}
	Let $\cat{A} \in\PrL$ be a monoidal category.
	We denote by $\int_{\mathbb{S}^1} \cat{A}$ its factorization homology on the circle, see \cite{AF} for more background on factorization homology and \cite{bzbj} for its applications in quantum topology. Excision, the locality property for factorization homology, tells us that $\int_{\mathbb{S}^1} \cat{A}$ is 
	 the tensor product  $\cat{A} \boxtimes_{  \cat{A}^\catf{e}   } \cat{A}$ over the enveloping algebra $\cat{A}^\catf{e} =   \cat{A} \boxtimes \cat{A}^{\otimes \op}$. In other words, it is the categorical version of the cocenter or Hochschild homology.
	
	Denote by $L:\cat{A}\to\int_{\mathbb{S}^1} \cat{A}$ the \emph{band functor} 
	induced by placing an interval on the circle near a fixed base point
	from \cite{bzbj2} (called  \emph{band tensor functor} there because it is monoidal if $\cat{A}$ is actually balanced braided).
	The following result connects the cyclic structure and the band functor with the central monad of Day-Street \cite{daystreet}, see also~\cite{bruguieresvirelizier} for more background on the central monad.
	
	\begin{theorem}\label{thmZ}
		Let $\cat{A}$ be a cp-rigid cyclic associative algebra in $\PrL$ and $L:\cat{A}\to\int_{\mathbb{S}^1} \cat{A}$ the band functor.
		Then the right adjoint $R: \int_{\mathbb{S}^1} \cat{A} \to \cat{A}$ is cocontinuous. The monad $Z=RL$ is given by
		\begin{align}
			ZX=\int^{P \in \cp(\cat{A})} P^\vee  \otimes X \otimes P \quad \text{for}\quad X\in\cat{A} \ ; \label{eqnT}
		\end{align}
	in other words, it is the generalization of the central monad of Day and Street.
	\end{theorem}
	
	\begin{proof}
		The adjunction $\otimes \dashv \delta$ is an adjunction in the bicategory of $\cat{A}$-bimodules (Remark~\ref{remcprigid}).
		This means that it is sent to an adjunction by the functor $\cat{A} \boxtimes_{  \cat{A}^\catf{e}   } - $ tensoring the enveloping algebra $\cat{A}^\catf{e}$.
		The functor $\cat{A} \boxtimes_{  \cat{A}^\catf{e}   } -$ sends $\otimes$ to 
		\begin{align} \cat{A}\simeq	 \cat{A} \boxtimes_{  \cat{A}^\catf{e}   }   \cat{A}^\catf{e} \ra{\cat{A} \boxtimes_{  \cat{A}^\catf{e}   }   \otimes} \cat{A} \boxtimes_{  \cat{A}^\catf{e}   }  \cat{A}=\int_{\mathbb{S}^1} \cat{A} \ , 
		\end{align} which can be identified with $L$. By the uniqueness of adjoints
	 $\delta$ must induce $R$ under tensoring with the enveloping algebra. This makes $R$ cocontinuous.
	 Explicitly, $R$ is given by
	 \begin{align}\label{eqndescriptionR} \int_{\mathbb{S}^1} \cat{A}= \cat{A} \boxtimes_{  \cat{A}^\catf{e}   }  \cat{A} \ra{\cat{A}\boxtimes _{\cat{A}^\catf{e}}\delta} \cat{A} \boxtimes_{  \cat{A}^\catf{e}   }  \cat{A}^\catf{e} \simeq \cat{A} \ . 
	 	\end{align} 
	 
	 Now $Z=RL$ is given by
	 \begin{align} \cat{A}\simeq	 \cat{A} \boxtimes_{  \cat{A}^\catf{e}   }   \cat{A}^\catf{e} \ra{\cat{A} \boxtimes_{  \cat{A}^\catf{e}   }   \otimes} \cat{A} \boxtimes_{  \cat{A}^\catf{e}   }  \cat{A}\ra{  \cat{A} \boxtimes_{  \cat{A}^\catf{e}   }  \delta    }  \cat{A} \boxtimes_{  \cat{A}^\catf{e}   }   \cat{A}^\catf{e}\simeq \cat{A}\ . 
	 \end{align}
	 This composition sends $X\in\cat{A}$ to $\delta \circ \otimes (I\boxtimes I) \act X$, where $\act$ is the $\cat{A}^{\catf{e}}$-action on $\cat{A}$.
	 Since $\delta \circ \otimes(I\boxtimes I)=\Delta$ is the coevaluation object, see Lemmas~\ref{lemmacpadj} and~\ref{lemmaDelta},
	 we arrive at
	 \begin{align}
	 	ZX = \Delta \act X = \int^{P\in\cp(\cat{A})} P^\vee \otimes X \otimes P \ . 
	 	\end{align}
	 After carefully extracting the monad structure from the adjunction $L\dashv R$ with its description through $\otimes$ and $\delta$, we see that it is induced by the maps
	 \begin{align}
	 	Q^\vee \otimes P^\vee \otimes X \otimes P \otimes Q \cong (P\otimes Q)^\vee \otimes X \otimes P\otimes Q \quad \text{for}\quad P,Q \in \cp(\cat{A}) \ , \quad X \in \cat{A}
	 	\end{align}
 	using the anti-monoidality of the duality. But these are exactly the maps inducing the monad structure for the central monad in~\cite{daystreet}.
	\end{proof}

	\begin{corollary}\label{cormonadmap}
		In the situation of Theorem~\ref{thmZ}, the adjunction $L\dashv R$ is monadic, i.e.\ the comparison map \begin{align}\Psi :  \int_{\mathbb{S}^1} \cat{A} \ra{\simeq} \cat{A}^Z\ , \quad Y \mapsto RY \quad \text{with}\quad RLRY\ra{\text{counit}} RY \end{align} is an equivalence.
		In other words, $\int_{\mathbb{S}^1} \cat{A}$ is equivalent to the category of algebras over the central monad.
	\end{corollary}
	
	\begin{proof}
		From \cite[Definition-Proposition 4.6]{bjsdualizability}, it follows that $\int_{\mathbb{S}^1} \cat{A}$ has $LP$ with $P \in \cp(\cat{A})$ as a set of compact projective generators. Now apply Proposition~\ref{propreconstruction} to the situation in Theorem~\ref{thmZ}.
	\end{proof}
	
	In the braided case, there are known results writing
$\int_{\mathbb{S}^1} \cat{A}$ as modules over the coend algebra \cite{bjsdualizability,kinnear}. 
The connection to the central monad, at this level of generality,
seems to be new.

For finite tensor categories, the forgetful functor $U:Z(\cat{A})\to \cat{A}$ from the Drinfeld center $Z(\cat{A})$ of $\cat{A}$ to $\cat{A}$ and its left adjoint also give  rise to the central monad via $Z=UF$. The main result of \cite{daystreet} identifies $Z(\cat{A})$ with the Eilenberg-Moore category
 $\cat{A}^Z$ of $Z$-algebras.
We will generalize this result to the cp-rigid setting through a monadic 
reconstruction that is `dual' to the one in Corollary~\ref{cormonadmap}
(this will be important later).

	\begin{proposition}\label{propZA}
		Let $\cat{A}$ be a cp-rigid cyclic associative algebra in $\PrL$.
		The cocontinuous forgetful functor $U: Z(\cat{A})\simeq \HOM_{\cat{A}^\catf{e}}(\cat{A},\cat{A}) \to \cat{A}$ obtained by evaluation at the unit has a left adjoint
		$F: \cat{A} \to Z(\cat{A})$
		and a right adjoint $G: \cat{A}\to Z(\cat{A})$. 
		\end{proposition}
	
	\begin{proof}
			We  apply $\HOM_{\cat{A}^\catf{e}}\left(-,\cat{A}\right)$ to the adjunction $\otimes \dashv \delta$ and obtain an adjunction whose right adjoint
		(we have to be careful about $\HOM_{\cat{A}^\catf{e}}\left(-,\cat{A}\right)$ reversing the arrows) is the map
		\begin{align}
			Z(\cat{A}) \simeq \HOM_{\cat{A}^\catf{e}}\left(\cat{A},\cat{A}\right) \ra{ \HOM_{\cat{A}^\catf{e}}\left(\otimes,\cat{A}\right)   } \HOM_{\cat{A}^\catf{e}}\left(\cat{A}^\catf{e},\cat{A}\right)  \simeq \cat{A} 
		\end{align}
	(the first equivalence is \cite[Proposition 3.6]{bjss})
		that we may easily see to be the forgetful functor $U:Z(\cat{A})\to \cat{A}$. This functor is cocontinuous
		because so is the evaluation $\HOM_{\cat{A}^\catf{e}}(\cat{A},\cat{A}) \to \cat{A}$ at the unit, and also
		 because it is induced by $\otimes$. Moreover, $U$ is continuous because it is the right adjoint of an adjunction. 
		 Since $U$ is also cocontinuous, it also has a right adjoint.
	\end{proof}

\begin{remark}\label{remhalfbraiding}	Let us spell out the construction of the left adjoint
	(we will not need the right adjoint).	By the above proof
	 we obtain a 
	description of the left adjoint $F:\cat{A}\to Z(\cat{A})$ to the forgetful functor generalizing the one in \cite{shimizuunimodular}, see also \cite[Section~2]{cardycase}:
	The left adjoint $F$ to $ U$ is given by
	\begin{align}
		\cat{A}\simeq \HOM_{\cat{A}^\catf{e}}\left(\cat{A}^\catf{e},\cat{A}\right) \ra{ \HOM_{\cat{A}^\catf{e}}\left(\delta,\cat{A}\right)   }\HOM_{\cat{A}^\catf{e}}\left(\cat{A},\cat{A}\right) \simeq Z(\cat{A}) \ . 
	\end{align}
	This composition sends $X\in\cat{A}$ to $\Delta' \otimes X \otimes \Delta''$ together with a half braiding  generalizing the non-crossing half braiding, induced by the bimodule structure of the coproduct $\delta : \cat{A}\to\cat{A}\boxtimes \cat{A}$,
	which at $Q \in \cp(\cat{A})$ is given by the isomorphism
		\begin{align}
				FX \otimes Q  \cong Q \otimes FX
			\end{align} whose 
		component at $P\in\cp(\cat{A})$
		is given by
		\begin{align}P^\vee \otimes X \otimes P \otimes Q \ra{b_Q} Q \otimes (P\otimes Q)^\vee \otimes X \otimes P\otimes Q\ .
			\end{align} 
	\end{remark}

	\begin{theorem}\label{thmZA}
		Let $\cat{A}$ be a cp-rigid cyclic associative algebra in $\PrL$.
		Then the Drinfeld center $Z(\cat{A})$ is canonically equivalent to the category of algebras over the central monad $Z:\cat{A}\to \cat{A}$ given by
		\begin{align} ZX = \int^{P \in \cp(\cat{A})} P^\vee \otimes X \otimes P \end{align} for $X\in\cat{A}$. 
	More explicitly, the map
		\begin{align}
			\Lambda : 	Z(\cat{A}) \ra{\simeq} \cat{A}^Z \ , \quad Y \mapsto UY \quad \text{with}\quad UFUY\ra{\text{counit}} UY \label{equivZA}
		\end{align}
		is an equivalence.
	\end{theorem}
	
	\begin{proof}
		The monad $UF$ from Proposition~\ref{propZA} agrees with the central monad $Z$. This can be extracted from the description of $F$ in  Remark~\ref{remhalfbraiding}.
		It remains to prove that the adjunction $F\dashv U$ is monadic.
		
	To this end, note that by \cite[Section~3.5]{yeralopen} $Z(\cat{A})\simeq \HOM_{\Pr}\left(\int_{\mathbb{S}^1} \cat{A},\Vect\right)$; therefore, $Z(\cat{A})$  has enough compact projective objects  because this is the case for $\int_{\mathbb{S}^1} \cat{A}$, see the proof of Corollary~\ref{cormonadmap}.
	
 The right adjoint $U$ is cocontinuous, and it is moreover conservative by \cite[Lemma 4.3]{bzbj} because $UY=0$ for $Y \in Z(\cat{A})$ clearly implies  $Y=0$.
		The fact that \eqref{equivZA} is an equivalence
		now follows once again from the Barr-Beck Theorem \cite[Chapter~VI.7, Theorem~1]{maclane}.
	\end{proof}

	\section{The Higman map\label{sechigman}}
	A cyclic associative algebra $\cat{A}$ in $\PrL$ uniquely extends to an open modular functor $\Ao$ \cite{envas} relying on the topological results in \cite{giansiracusa} and the characterization of cyclic associative algebras \cite{cyclic}. This open modular functor $\Ao$ can be evaluated at surfaces $\Sigma$ (for us, a surface is a compact oriented smooth manifold, possibly with boundary) that have at least one  boundary component per connected component and have $n \ge 0$ marked intervals in their boundary.
	For such a surface, $\Ao$ produces a cocontinuous functor $\Ao(\Sigma;-):\cat{A}^{\boxtimes n}\to\Vect$. 
	If $\Sigma'$ arises from $\Sigma$ by gluing a pair of marked intervals together, $\Ao$ comes with a canonical isomorphism
	\begin{align}
		\Ao(\Sigma; \dots,\Delta',\dots,\Delta'',\dots)\cong \Ao(\Sigma',\dots) \ , 
		\end{align}
where the coevaluation object $\Delta = \int^{P\in\cp(\cat{A})} P^\vee \boxtimes P$ 
 is inserted
	in the slots affected by the gluing.
	Since $\Ao$ is cocontinuous,
		\begin{align}
	\int^{P\in\cp(\cat{A})}	\Ao(\Sigma; \dots,P^\vee,\dots,P,\dots)\cong \Ao(\Sigma',\dots) \ .
	\end{align}
	We refer to this gluing behavior as \emph{excision}.
	
		\begin{lemma}\label{lemmaZtop}
		For a cp-rigid cyclic associative algebra $\cat{A}$ in $\PrL$, the central monad can be obtained by evaluation of the modular extension $\Ao$ on a cylinder with two marked intervals living on different circles:
		\begin{align}
			\label{eqnZtop}	Z = \Ao \left(\begin{array}{c} \begin{tikzpicture}[scale=0.5]
			\begin{pgfonlayer}{nodelayer}
			\node [style=none] (0) at (0, -0.5) {};
			\node [style=none] (1) at (-0.5, 0.75) {};
			\node [style=none] (2) at (0.5, 0.75) {};
			\node [style=none] (3) at (0, -0.5) {};
			\node [style=none] (4) at (-1, 2.5) {};
			\node [style=none] (5) at (1, 2.5) {};
			\node [style=none] (7) at (-0.5, 0.75) {};
			\node [style=none] (8) at (0.5, 0.75) {};
			\node [style=none] (10) at (0, -0.5) {};
			\node [style=none] (11) at (0, -0.5) {};
			\node [style=none] (12) at (-0.5, 0.75) {};
			\node [style=none] (13) at (0.5, 0.75) {};
			\end{pgfonlayer}
			\begin{pgfonlayer}{edgelayer}
			\draw [in=-90, out=-180, looseness=0.75] (0.center) to (4.center);
			\draw (4.center) to (5.center);
			\draw [in=0, out=-90, looseness=0.75] (5.center) to (3.center);
			\draw [bend right=90, looseness=2.75] (8.center) to (7.center);
			\draw [style=open] (4.center) to (5.center);
			\draw (12.center) to (13.center);
			\draw [style=open] (12.center) to (13.center);
			\end{pgfonlayer}
			\end{tikzpicture}
			\end{array}\right):\cat{A}\to\cat{A} \ , 
		\end{align} where the smaller marked interval is incoming while the bigger one is outgoing. 
		In particular, $Z^n I \in \cat{A}$ for $n\ge 0$ is the object associated by $\Ao$ to the disk with $n$ punctures and one outgoing marked interval.
	\end{lemma}
	
	\begin{proof}
		The right-hand side of \eqref{eqnZtop} is \begin{align} \cat{A}\to\cat{A} \ , \quad X \mapsto \int^{P\in \cp (\cat{A})} P^\vee \otimes X \otimes P\end{align} by excision for $\Ao$.
		The rest follows from Theorem~\ref{thmZ}.
	\end{proof}

The open modular functor $\Ao$ extends to factorization homology of the circle
\cite[Section~5]{envas}. This is used in \cite{voaribgraph} to extend it to
	an open-closed modular functor $\blockA$ with singularities 
	 sending $\cat{A}$ to the interval and $\int_{\mathbb{S}^1} \cat{A}$ to the circle.
	The addition `with singularities' is needed because closed surfaces are only allowed if they have punctures. Moreover, a puncture has to be added when gluing boundary circles.
	We will not recall the construction of $\blockA$ because we will see in the cp-rigid case that there is an alternative construction in terms of string-nets.
	
	The evaluation of $\blockA$
	\begin{align}
	\label{eqnpairingbeta}	\beta = \blockA \left(\begin{array}{c}\begin{tikzpicture}[scale=0.5]
	\begin{pgfonlayer}{nodelayer}
	\node [style=none] (0) at (-2, 2) {};
	\node [style=none] (1) at (-2, 1) {};
	\node [style=none] (2) at (-2, -1) {};
	\node [style=none] (3) at (-2, -2) {};
	\end{pgfonlayer}
	\begin{pgfonlayer}{edgelayer}
	\draw [style=open, bend right=90, looseness=1.75] (1.center) to (0.center);
	\draw [style=open, bend right=90, looseness=1.75] (0.center) to (1.center);
	\draw [style=open, bend right=90, looseness=1.75] (3.center) to (2.center);
	\draw [style=open, bend right=90, looseness=1.75] (2.center) to (3.center);
	\draw [bend left=90, looseness=3.25] (1.center) to (2.center);
	\draw [bend left=90, looseness=2.50] (0.center) to (3.center);
	\end{pgfonlayer}
	\end{tikzpicture}\end{array}\hspace*{-0.5cm}\right) : \int_{\mathbb{S}^1} \cat{A} \boxtimes \int_{\mathbb{S}^1} \cat{A} \to\Vect
	\end{align}
	on the cylinder with two parametrized boundary circles is the \emph{Higman pairing}~\cite[Section~8]{voaribgraph}. 
	It satisfies
	\begin{align}
		\beta(LX ,LY) = \tr (\ell_X r_Y) \ , \label{eqntracepairing}
		\end{align}
	where on the right-hand side we see the bicategorical trace \cite{pontoshulman} and  
	the composition of the functors of left and right multiplication with $X$ and $Y$, respectively.
	
	After 
	adjoining one copy of $\int_{\mathbb{S}^1} \cat{A}$ to the right,
	we obtain
	the map
	\begin{align} H: \int_{\mathbb{S}^1} \cat{A} \to Z(\cat{A})
		\end{align} that we refer to as the \emph{Higman map} \cite[Theorem~8.5 \& Corollary~8.6]{voaribgraph} because it categorifies the Higman map of a symmetric Frobenius algebra, see e.g.~\cite{broue}, as is clear from  \eqref{eqntracepairing}.
	
	The pairing \eqref{eqnpairingbeta} is expected to help decide whether an open modular functor built
	from a cyclic associative algebra $\cat{A}$ extends to an open-closed one placing $\int_{\mathbb{S}^1} \cat{A}$ on the circle.
	If we are asking that this open-closed modular functor extends $\blockA$ or the non-compact extension in \cite{bsz}, then non-degeneracy of $\beta$ is necessary. It seems plausible that the non-degeneracy of $\beta$ is in fact enough to construct the extension. We know that similar beliefs are shared by the authors of  \cite{bsz}. In the finite rigid case, the extension exists \cite{sn}; $\beta$ is part of this construction and therefore non-degenerate \cite[Remark 8.9]{voaribgraph}.

	It is a consequence of the two-fold monadic reconstruction involving the central monad from above that the Higman pairing is non-degenerate in the cp-rigid case:
	
	\begin{theorem}\label{thmhigman}
		Let $\cat{A}$ be a cp-rigid cyclic associative algebra in $\PrL$.
		The Higman pairing 
		\begin{align}
		\beta  : \int_{\mathbb{S}^1} \cat{A} \boxtimes \int_{\mathbb{S}^1} \cat{A} \to\Vect
		\end{align}
		is non-degenerate.
	\end{theorem}

	\begin{proof}
		Of course, the pairing $\beta$ is non-degenerate if and only if the Higman map $H:\int_{\mathbb{S}^1} \cat{A}\to Z(\cat{A})$
		is an equivalence.
		
		Both $L\dashv R$ and $F\dashv U$ are monadic and induce $Z$ via $RL\cong Z\cong UF$ as we have seen in Section~\ref{secfhcenter}.
		In the category of adjunctions whose left adjoint is defined on $\cat{A}$ and which produce the monad $Z$ on $\cat{A}$, any monadic adjunction is a terminal object, which implies that there is a unique comparison functor
		$K: \int_{\mathbb{S}^1} \cat{A}\to Z(\cat{A})$
		such that
		$UK\cong R$ and $KL\cong F$ via isomorphisms
		compatible with the above identifications $RL\cong Z\cong UF$,
		 and this functor is then necessarily an equivalence, see e.g.~\cite[Proposition 5.2.13]{riehlcat}. 
		
		The functor $R$, with its description in \eqref{eqndescriptionR}, satisfies $R\cong UH$ as follows from the description of the Higman map in \cite[Theorem 8.5]{voaribgraph}.
		From the same result in combination with Remark~\ref{remhalfbraiding}, we conclude $HL\cong F$. 
		These isomorphisms are compatible with the above identifications $RL\cong Z\cong UF$.
		But this means that $H$ is the unique comparison functor and hence an equivalence.
	\end{proof}

	For a symmetric Frobenius algebra $A$ over an algebraically closed field of characteristic zero,
	the Higman pairing is non-degenerate if and only if $A$ is separable. This can for instance be extracted from \cite{aguiar}; see
	\cite[Section~8.3]{voaribgraph} for a summary of these standard facts.
	Clearly, cp-rigidity is also a separability condition: The monoidal product is split as bimodule map by the coproduct via an adjunction.
	Theorem~\ref{thmhigman} shows that this sort of separability implies the `pairing separability'. 
	We do not know whether the converse holds.

	\begin{remark}
		In the braided case, \cite[Proposition 3.13]{bjss} gives an equivalence $\int_{\mathbb{S}^1} \cat{A}\simeq Z(\cat{A})$ that makes use of the braiding, so it is not obvious whether it could be isomorphic to the Higman map. Note that the result in Theorem~\ref{thmhigman} is really that $H$ is an equivalence, not just that one exists. This problem is already well known for symmetric Frobenius algebras in vector spaces: Separability is equivalent to the Higman map being an isomorphism. The vector spaces $A/[A,A]$ and $Z(A)$ being abstractly isomorphic is not equivalent to separability. Actually, they always are isomorphic in \emph{some} way simply because they have the same dimension.
		\end{remark}

	\section{An open-closed modular functor via string-nets: the cp-rigid case\label{secsn}}
	In the cp-rigid case, the Higman pairing is non-degenerate.
	By the expectation mentioned above,
	one would now hope that one can build an open-closed modular functor, see \cite[Section~3]{sn} for the definition.
	Indeed, this is the case:

	\begin{theorem}\label{thmsn}
		Let $\cat{A} \in \PrL$ be a cp-rigid cyclic associative algebra.
		Then the singularities of the open-closed functor with singularities
		can be removed: There is an extension $\blockA$
		 to an open-closed modular functor sending $\cat{A}$ to the interval and $Z(\cat{A})$, as a cyclic framed $E_2$-algebra, to the circle.
	\end{theorem}

Alternatively, $\int_{\mathbb{S}^1} \cat{A}$ can be viewed as the value on the circle.
But as part of the above statement both $\int_{\mathbb{S}^1} \cat{A}$ and $Z(\cat{A})$ become self-dual and are hence also identified with each other, namely via the Higman map.
	Actually, the  proof below does not use that the Higman map is an equivalence in the cp-rigid case.
Therefore, we may see 
Theorem~\ref{thmsn} as providing an alternative proof of that fact because the Higman pairing appears as part of the open-closed extension
and hence needs to be non-degenerate.
	
	\begin{proof}[\slshape Proof of Theorem~\ref{thmsn}]
		The string-net construction from \cite{sn}
		that generalizes the Levin-Wen string-nets \cite{levinwen,kirillovsn} to the finite rigid, but non-semisimple case 
		 can be further generalized from the projective objects of a pivotal finite tensor category to the compact projective objects of a cp-rigid cyclic associative algebra. 
		 The string-net construction
		 considers graphs embedded into surfaces whose edges are labeled with compact projective objects and whose vertices are labeled by morphisms. One imposes local relations coming from the evaluation of the graphical calculus in disks.
		 The details are presented in \cite[Section~2 \& 3]{sn} for the tensor ideal of projective objects, but it generalizes to the case at hand because  
		 the planar graphical calculus is still available. Moreover, we need the fact that the monoidal product of compact projective objects is compact projective,
		  and the fact that the 
		   duality squares to the identity and preserves compact projective objects. 
		  This holds thanks to Lemma~\ref{lemmacp} and Proposition~\ref{propcyclassoc}.
		  
		  For a surface $\Sigma$ such that $S\subset \partial \Sigma$ is the parametrized part of the boundary, this provides us with a functor $\catf{sn}_\cat{A}(\Sigma;-):\catf{sn}_\cat{A}(S) \to \Vect$ defined on the string-net category $\catf{sn}_\cat{A}(S)$ obtained by the evaluation of the string-net construction on $S\times [0,1]$. The excision argument from \cite[Theorem 3.2]{sn} (see also \cite{rst}) generalizes and gives us an open-closed modular functor $\catf{sn}_\cat{A}$ with values in the symmetric monoidal bicategory $\Bimod$ of linear categories, profunctors and linear natural transformations.
		  This is the analogue of \cite[Theorem 3.3]{sn}.
		
		After cocompletion, i.e.\ after composing with the symmetric monoidal embedding $\Bimod \to \PrL$, see e.g.~\cite[Section~1.1]{skeinfin},
		we obtain an open-closed modular functor $\catf{SN}_\cat{A}$ (the capital letters indicate the cocompletion)
		with values in $\PrL$ whose open sector agrees with $\Ao$, as the same comparison argument as in  \cite[Section~4]{envas} shows because both constructions agree on disks with marked intervals.
		
		Now let $P,Q \in \cp(\cat{A})$, and denote by abuse of notation the corresponding objects in $\catf{sn}_\cat{A}(\mathbb{S}^1)$ obtained by placing these objects on an interval on the circle.
		Then by excision 
		\begin{align} \Hom_{ \catf{sn}_\cat{A}(\mathbb{S}^1)   } (P,Q) \cong \Ao(\mathbb{S}^1\times [0,1];P^\vee,Q)\cong \cat{A}\left(P,\int^{S\in \cp(\cat{A})} S^\vee \otimes Q\otimes S  \right)\ , \end{align} and the argument from
		\cite[Proposition 4.2]{sn} identifies $\catf{sn}_\cat{A}(\mathbb{S}^1)$ with the full subcategory of the Kleisli category $\cat{A}_Z$ of the central monad spanned by the compact projective objects of $\cat{A}$.
		Together with 
		\cite[Lemma 5.2.14]{riehlcat}, this gives us the inclusions $\catf{sn}_\cat{A}(\mathbb{S}^1)\subset \cat{A}_Z \subset \cat{A}^Z$ that send a compact projective object $P\in \cp(\cat{A})$ to the free $Z$-algebra $FP$. Since the forgetful functor $U:Z(\cat{A})\simeq \cat{A}^Z \to \cat{A}$ is cocontinuous, $FP$ is compact projective.
		Conversely, all compact projective objects $Q \in \cat{A}^Z$ are colimits of objects of the form $FP$ for compact projective objects $P\in\cp(\cat{A})$:
		By \cite[Lemma 4.3.3]{borceux} $Q$ is a coequalizer of free $Z$-algebras $FX$, where however $X \in \cat{A}$ need not be compact projective. But $X$ in turn is a colimit of compact projective objects, and $F$ is cocontinuous, so $Q$ is a colimit of free $Z$-algebras on compact projective objects. 
		This implies that the inclusion $\catf{sn}_\cat{A}(\mathbb{S}^1)\subset \cat{A}_Z \subset \cat{A}^Z$ induces an equivalence $\catf{SN}_\cat{A}(\mathbb{S}^1) \simeq \cat{A}^Z$ after cocompletion. Now Theorem~\ref{thmZA} tells us that the value of $\catf{SN}_\cat{A}$ on the circle is equivalent to $Z(\cat{A})$. By virtue of being the value of the modular functor on the circle, $Z(\cat{A})$ inherits a cyclic framed $E_2$-structure. For the proof that the underlying braided structure agrees with the `usual' one, the argument from \cite[Section~6]{sn} applies. 
	\end{proof}

\begin{corollary}\label{corforgetful}
	Let $\cat{A} \in \PrL$ be a cp-rigid cyclic associative algebra. Denote by $\blockA$ the open-closed modular functor built from $\cat{A}$ through Theorem~\ref{thmsn}.
	For any surface $\Sigma$ with $p\ge 0$ parametrized boundary circles and $q\ge 0$ marked intervals and
	$X_1,\dots,X_p \in Z(\cat{A})$ and $Y_1,\dots,Y_q \in \cat{A}$ and a possibly empty collection $S$ of punctures in the interior of $\Sigma$,
	 there are canonical mapping class group equivariant epimorphisms
	\begin{align}
		u_{T \subset S} : \blockA(\Sigma \setminus S ; X_1,\dots,X_p,Y_1,\dots,Y_q) \to \blockA(\Sigma \setminus T ; X_1,\dots,X_p,Y_1,\dots,Y_q) 
		\end{align}
	forgetting all punctures not belonging to a subset $T\subset S$,
	such that these forgetful maps satisfy
	\begin{align}
		u_{R \subset T}\circ u_{T\subset S} = u_{R \subset S}\label{eqnucomp}
		\end{align} for inclusions $R\subset T \subset S$. 
	\end{corollary}

\begin{proof}
	This is a consequence of the string-net description that we have established in Theorem~\ref{thmsn} because string-nets are functorial with respect to embeddings. We mention that this functoriality can be further formalized \cite{fsy-double}, but this is not even needed here. In particular,  we can forget points, 
	 see also \cite[Section~6]{envas}.
	Since we can always make a string-net avoid a point, such forgetful maps are always surjective for the $\Bimod$-valued modular functor (the uncocompleted string-net construction
	in the proof of Theorem~\ref{thmsn}), and then also for the $\PrL$-valued one because colimits preserve epimorphisms.

	The forgetful maps are moreover mapping class group equivariant, simply by the geometric origin of the mapping class group action on string-nets.
	The geometric origin of the forgetful maps also immediately proves \eqref{eqnucomp}.
	\end{proof}

	\section{Homology of cyclic algebras via modular extension\label{secchain}}
	In this section, we prove the main result of this article.
We begin by applying the standard bar resolution of a monad \cite[Section~8.6]{weibel} to the central monad of a cp-rigid cyclic associative  algebra:
	
	\begin{lemma}\label{lemmasimplicial}
		Let $\cat{A}$ be a cp-rigid cyclic associative algebra in $\PrL$
		 and $Z$ its central monad with its free $Z$-algebra functor $F:\cat{A}\to \cat{A}^Z$ left adjoint to the forgetful functor $U:\cat{A}^Z \to \cat{A}$. For any $X\in\cat{A}^Z$, the counit $FUX\to X$ provides an augmentation
		for the simplicial object $X_\bullet$ given by $(FU)^{n+1}X$ in level $n\ge 0$ whose face and degeneracy maps come from the monad structure of $Z=UF$:
		\begin{equation}\label{eqnsimplicial}
			\begin{tikzcd}
				\displaystyle \dots  \ar[r, shift left=4] \ar[r, shift left=-4] \ar[r] &  	\displaystyle FUFU X \ar[r, shift left=2] \ar[l, shift left=2]   \ar[r, shift right=2] \ar[l, shift right=2]
				& \displaystyle FUX \ar[r] \ar[l] & X\ .   
			\end{tikzcd}
		\end{equation}
		This augmentation provides a quasi-isomorphism
		\begin{align}
			|X_\bullet| \ra{\simeq} X
		\end{align} of differential graded $Z$-algebras.
		In particular,
		\begin{equation}\label{eqncoeq}
			\begin{tikzcd}
				\displaystyle FUFU X \ar[r, shift left=2] \ar[r, shift right=2]
				& \displaystyle FUX \ar[r] & X\   
			\end{tikzcd}
		\end{equation}
		is a coequalizer of $Z$-algebras.
	\end{lemma}
	
	The coequalizer~\eqref{eqncoeq} is a consequence of this standard resolution, but can also be established directly
	\cite[Lemma 4.3.3]{borceux}.
	
	\begin{definition}
		For a cp-rigid cyclic associative algebra $\cat{A}$ and  a surface $\Sigma$ with $n$ parametrized boundary components, at least one per connected component, we set
		\begin{align} \blockAT(\Sigma; X_1,\dots,X_n)= \blockA(\Sigma;\Psi^{-1} X_1 ,\dots,\Psi^{-1} X_n) \end{align}
		for $X_1,\dots,X_n \in \cat{A}^Z$, with the equivalence $\Psi : \int_{\mathbb{S}^1}\cat{A}\ra{\simeq} \cat{A}^Z$ from Corollary~\ref{cormonadmap}.
	\end{definition}
	
	\begin{lemma}\label{lemmasimplicial2} Denote by $\Sigma_*$ the surface obtained from $\Sigma$ by replacing each parametrized boundary circle
		 by a marked interval around the image of a fixed base point on $\mathbb{S}^1$ under the parametrization.
		There is a canonical isomorphism \begin{align} \blockAT(\Sigma; (FU)^{n+1} X_1,\dots, (FU)^{n+1}X_n) \cong 
			\Ao(\Sigma_*;
			Z^n UX_1,\dots,Z^n UX_n )
		\end{align} for $X_1,\dots,X_n \in \cat{A}^Z$ natural in the boundary labels and in $\Sigma$.
	\end{lemma}

	\begin{proof}
		The statement is a consequence of the  isomorphisms
		\begin{align} \blockAT(\Sigma; (FU)^{n+1} X_1,\dots, (FU)^{n+1}X_n) &= \blockA(\Sigma; \Psi^{-1} (FU)^{n+1} X_1,\dots, \Psi^{-1} (FU)^{n+1}X_n) \\&\cong \blockA(\Sigma; \Psi^{-1} FZ^nU X_1,\dots, \Psi^{-1}  FZ^nU X_n)\quad \text{because}\quad Z=UF \\ &\cong \blockA(\Sigma; LZ^nU X_1,\dots, L Z^nU X_n)\quad \text{by \cite[Proposition~5.2.13]{riehlcat}} \\&\cong
			\Ao(\Sigma_*; Z^nU X_1,\dots,  Z^nU X_n) \quad \text{by the definition of $\blockA$}
		\end{align}
		that each are natural in the boundary labels and $\Sigma$.
	\end{proof}
	
	\begin{proposition}\label{propso} Let $\Sigma$ be a connected closed surface and denote by $\Sigma_n$ 
		the surface $\Sigma$ with $n\ge 1$ punctures.
		For any cp-rigid cyclic associative algebra $\cat{A}$, the central monad induces a  simplicial vector space
		\begin{equation}\label{eqnsimplicialAo}
			\begin{tikzcd}
				\displaystyle \dots  \ar[r, shift left=4] \ar[r, shift left=-4] \ar[r] &  	\displaystyle \Ao(\Sigma_2) \ar[r, shift left=2] \ar[l, shift left=2]   \ar[r, shift right=2] \ar[l, shift right=2]
				& \displaystyle \Ao(\Sigma_1)  \ar[l]     
			\end{tikzcd}
		\end{equation}
		carrying an action of the mapping class group of $\Sigma$ with one parametrized boundary component added.
	\end{proposition}
	
	\begin{proof}
		We have the simplicial $Z$-algebra $I_\bullet$ from Lemma~\ref{lemmasimplicial}.
		Let $\Sigma^{(1)}$ be the surface obtained by adding a boundary component to $\Sigma$.
		Now $\blockAT(\Sigma^{(1)} ; I_\bullet)$ is a simplicial vector space.
		It just remains to prove that it is the one from \eqref{eqnsimplicialAo}:
		Indeed, by Lemma~\ref{lemmasimplicial2}
		\begin{align}\label{eqnblockres} \blockAT(\Sigma^{(1)} ; I_n) \cong \Ao(\Sigma^{(1)}    _*     ;    Z^n I     ) \ . 
		\end{align}
		By Lemma~\ref{lemmaZtop} the object $Z^n I$ is the evaluation of $\Ao$ 
		on a disk with one outgoing marked interval and $n$ punctures.
		By excision for $\Ao$ this means that $\Ao(\Sigma ^{(1)}  _*     ;    Z^n I     ) $ is the evaluation of $\Ao$ on $\Sigma$ with $n+1$ added punctures. Therefore, \begin{align}\label{eqnblockres2} \blockAT(\Sigma^{(1)} ; I_n) \cong \Ao(\Sigma_{n+1}     ) \ , 
		\end{align}
	and	the simplicial vector space
	 $\blockAT(\Sigma^{(1)} ; I_\bullet)$ indeed produces  the simplicial vector space \eqref{eqnsimplicialAo}. By \eqref{eqnblockres} the open-closed modular functor built from $\cat{A}$ adds an action of the mapping class group of $\Sigma^{(1)}$ to this simplicial vector space.
	\end{proof}

\begin{remark}
	In Proposition~\ref{propso}, the face maps come from the monad structure.
	In the string-net picture, however, the $i$-th face map agrees 
	also with the forgetful map from Corollary~\ref{corforgetful}
	 deleting the $i$-th point. This is a consequence of the connection between the string-net modular functor and $\Ao$ appearing in the proof of Theorem~\ref{thmsn}.
	\end{remark}

		\begin{theorem}\label{thmmcg}
		Let $\Sigma$ be a connected closed surface and denote by $\Sigma_n$ 
		the surface $\Sigma$ with $n\ge 1$ punctures.
		For any cp-pivotal monoidal category $\cat{A}$ with compact unit, the open-closed modular functor associated to $\cat{A}$ induces a chain complex
		\begin{equation}
			\dots \to \Ao(\Sigma_3) \to  \Ao(\Sigma_2) \to \Ao(\Sigma_1)  
		\end{equation}
		that we denote by $\C_*(\Sigma)$. 
		Its homology $\H_*(\Sigma)$ comes with an action of the mapping class group $\Map(\Sigma)$. 
	\end{theorem}

The complex in Theorem~\ref{thmmcg} can also be described as the homotopy colimit of the simplicial object from Proposition~\ref{propso}; for this standard fact about simplicial vector spaces, see e.g.~\cite[Theorem~18.7.4]{hirschhorn}.
This description is quite instructive: It tells us that the complex is really obtained by taking $\Ao(\Sigma_1)$ and dividing out, in a homotopy coherent way, the relation that the point can be moved freely relative to string-nets.

\begin{proof}[\slshape Proof of Theorem~\ref{thmmcg}]
	The chains on the simplicial object from Proposition~\ref{propso} provide a chain complex $\C_*(\Sigma)$
	\begin{equation}
		\dots \to \Ao(\Sigma_3) \to  \Ao(\Sigma_2) \to \Ao(\Sigma_1)  
	\end{equation}
	with an action of $\Map(\Sigma^{(1)})$.

	As for the homological representations of mapping class groups in \cite{svea2}, we proceed by showing that the action descends along the epimorphism $u:\Map(\Sigma^{(1)}) \to \Map(\Sigma)$ featuring in the \emph{Birman sequence}~\cite{birman}, see \cite[Theorem~4.6]{farbmargalit} for a textbook reference, or rather its combination with the capping sequence \cite[Proposition 3.19]{farbmargalit}.
	This combination tells us that the fundamental group of the unit tangent bundle of $\Sigma$ surjects onto the kernel of $u$ via the push map.
	
	Let now $f \in \Map(\Sigma^{(1)})$ be a mapping class with $u (f)=1$.
	The mapping class $f$ acts by a simplicial automorphism $f_*$ on the simplicial vector space in Proposition~\ref{propso}.
	We will exhibit a simplicial homotopy to the identity.
	In simplicial degree $n\ge 0$, we have the vector space 
	$\Ao(\Sigma_{n+1})$ obtained by evaluating $\Ao$ on $\Sigma$ with $n+1$ punctures $p_0,\dots,p_n$.
	Since $u(f)=1$, there is an isotopy $H: \Sigma \times [0,1]\to \Sigma$ deforming $f$ into the identity. 
	But this isotopy will \emph{not} be relative to the marked points.
	By the above description of the kernel of $u$ it will move a disk containing the points along a loop during which the disk may also undergo a rotation.
	We think of the punctures $p_0,\dots,p_n$ as arranged on a line, from left to right.
	Moreover, we arrange for the loop to start and end to the right of $p_n$.
	Consider the puncture $p_i$ for $0\le i\le n$.
	We can now define a map $h_i : \Ao(\Sigma_{n+1}) \to \Ao(\Sigma_{n+2})$ 
	as follows:
	Double the point $p_i$ and call the new copy $p_i'$.
	For the vectors  
	in $\Ao(\Sigma_{n+1})$, we have the string-net description thanks to Theorem~\ref{thmsn}.
	A string-net in $\Sigma$ with $n+1$ punctures yields a well-defined string-net in a surface with $n+2$ punctures \emph{after doubling $p_i$}.
	 Next place a disk around the points $p_i',p_{i+1},\dots,p_n$ and push
	along the above described loop.
	This defines a diffeomorphism of $\Sigma$ with $n+2$ punctures, hence acts on string-nets and provides for us the map $h_i : \Ao(\Sigma_{n+1}) \to \Ao(\Sigma_{n+2})$.
	By construction we obtain $\partial_0 h_0=f_*$ and $\partial_{n+1}h_n = \id$. 
	For $i<j$, we clearly have $\partial_i h_j = h_{j-1} \partial_i$. For $i\ge 1$, observe that $\partial_i h_i$ leaves the punctures $p_0,\dots,p_{i-1}$ in place and pushes along $p_i',p_{i+1},\dots,p_n$, which implies $\partial_i h_i = \partial_i h_{i-1}$. For $i>j+1$, we observe $\partial_i h_j = h_j \partial_{i-1}$. Similarly, we have compatibilities with the degeneracy maps, but 
	 the compatibilities with the face maps are enough to obtain a chain homotopy from the map induced by $f$ to the identity.
\end{proof}

	\begin{corollary}\label{cordegreezero}
		The zeroth homology 	$\H_0(\Sigma)$ is $\Map(\Sigma)$-equivariantly isomorphic to $\blockA(\Sigma)$, the value of the open-closed modular functor for $\cat{A}$ on the closed surface $\Sigma$. 
	\end{corollary}

\begin{proof}
	Corollary~\ref{corforgetful} gives us a $\Map(\Sigma_1)$-equivariant
	epimorphism $\Ao(\Sigma_1) \to \blockA(\Sigma)$, and since the map $\Map(\Sigma_1) \to \Map(\Sigma)$ is an epimorphism, it suffices to prove that $\Ao(\Sigma_1) \to \blockA(\Sigma)$ induces an isomorphism $\H_0(\Sigma) \cong \blockA(\Sigma)$. 
	To this end, use the cocontinuity of $\blockAT(\Sigma^{(1)} ; -)$ together with $\blockAT(\Sigma)=\blockAT(\Sigma^{(1)} ; I)$ for $I\in\cat{A}^Z$ and the coequalizer~\eqref{eqncoeq} to conclude with the same calculations as in the proof of Proposition~\ref{propso}
	\begin{equation} 
	\blockA(\Sigma) \cong \catf{coeq} \left(\begin{array}{c} 
	\begin{tikzcd}
			\displaystyle \blockAT(\Sigma^{(1)} ;FUFU I) \ar[r, shift left=2] \ar[r, shift right=2]
			& \displaystyle \blockAT(\Sigma^{(1)} ;FUI)   
		\end{tikzcd}\end{array}\right) 
\stackrel{\eqref{eqnblockres2}}{\cong} \catf{coeq} \left(\begin{array}{c} 
	\begin{tikzcd}
		\displaystyle \Ao(\Sigma_2) \ar[r, shift left=2] \ar[r, shift right=2]
		& \displaystyle \Ao(\Sigma_1)  
\end{tikzcd}\end{array}\right) \ , 
	\end{equation} where the parallel arrows in the last line are by construction the two face maps between degree one and zero.
This exhibits $\blockAT(\Sigma)$ as the zeroth homology $\H_0(\Sigma)$ via the map $\Ao(\Sigma_1) \to \blockA(\Sigma)$ as desired.
	\end{proof}

	\spaceplease
	
	\section{The  connection to Davydov-Yetter cohomology\label{secribbon}}
	
	Let $\cat{A}$ be a cp-pivotal monoidal category in $\PrL$ with compact unit.
	For $\Sigma = \mathbb{S}^2$, the complex from Theorem~\ref{thmmcg}
	gives us
	\begin{align}\label{eqnkappacx}
		\dots \to \kappa(I,Z^3 I) \to  \kappa(I,Z^2 I) \to \kappa(I,ZI) \to \kappa(I,I)\ , 
		\end{align}
	where $\kappa : \cat{A}\boxtimes \cat{A}\to\Vect$ is determined by $\kappa(P,Q)=\cat{A}(I,P\otimes Q)$ on compact projective objects.
	We will now explain that this
	 is the complex calculating the \emph{Davydov-Yetter homology} (rather than \emph{co}homology) with the monoidal unit as coefficients~\cite{craneyetterdeform,davydov1,yetter2,yetter1}, with the appropriate adjustments made to treat cyclic associative algebras in $\PrL$.

	First let us recall the definition of Davydov-Yetter cohomology, but let us concentrate on the context in which Davydov-Yetter is most often studied, namely for finite tensor categories in the sense of \cite{etingofostrik}.
		The Davydov-Yetter cohomology
	of a finite tensor category $\cat{A}$ with coefficients $X,Y \in Z(\cat{A})$ is calculated by the complex
	\begin{align} C_\catf{DY}^n (\cat{A};X,Y) = Z(\cat{A}) ((FU)^{n+1} X,Y)\cong \cat{A} (Z^n UX,UY) \label{eqndydef}\end{align}
	with the differential arising from the simplicial structure inherited from the adjunction $F\dashv U$ via the standard resolution as in Lemma~\ref{lemmasimplicial}.
	Note that \eqref{eqndydef} is not the original definition, but an important alternative construction of the Davydov-Yetter complex in
	\cite[Theorem 3.11]{ghs}. We might as well 
	recover the connection to Davydov-Yetter cohomology through  its closely related description via relative Ext groups   for the resolvent pair $F\dashv U$~\cite[Theorem~1]{fgs-dy}. 
	
	More complicated coefficients are possible, but we will be content with the version above.
	If $X=Y=I$, then the resulting complex  $C_\catf{DY}^n (\cat{A})=C_\catf{DY}^n (\cat{A};I,I)$ calculates the traditional, most basic Davydov-Yetter cohomology of $\cat{A}$. 
	
For the comparison with \eqref{eqnkappacx}, assume	
	  that $\cat{A}$ is a pivotal finite tensor category.
	It becomes a cyclic associative algebra in $\Rexf$, the symmetric monoidal bicategory of finite categories, right exact functors and linear natural transformations. The monoidal unit of $\Rexf$ is the category $\vect$ of finite-dimensional vector spaces over our ground field.
	The pairing $\kappa : \cat{A} \boxtimes \cat{A}\to\vect$ is still determined by $\kappa(P,Q)=\cat{A}(I,P\otimes Q)$ for $P,Q \in \Proj\cat{A}$ by our conventions, but since the hom functor is not right exact while the pairing must be,
	 we obtain
	$\kappa(X,Y)=\cat{A} (X\otimes Y,\alpha^{-1})^*$ for $X,Y \in \cat{A}$ by \cite{shibatashimizu,tracesw} with the inverse of the distinguished invertible object $\alpha \in \cat{A}$ from \cite{eno-d}. This means by \cite{cyclic} that $\alpha^{-1}$ shows up as the dualizing object for the pivotal Grothendieck-Verdier category \cite{bd} by which the cyclic associative algebra $\cat{A}$ is classified. We would like to avoid this subtlety here and will ask $\cat{A}$ to be \emph{spherical} in the sense of \cite{dsps}. By \cite[Theorem 1.3]{shibatashimizu} this gives us $\cat{A}(I,P)\cong \cat{A}(P,I)^*$ for $P\in \Proj\cat{A}$ via a two-sided modified trace \cite{mtrace}. It also has the effect that the cyclic structure on $Z(\cat{A})$ is really the rigid one as explained after \cite[Theorem~7.1]{sn}, so that $Z(\cat{A})$ is a modular category in the traditional sense \cite{shimizuribbon}; if $\cat{A}$ is not spherical, the dualizing object of $Z(\cat{A})$ is actually $\alpha^{-1}$ seen as an object in the Drinfeld center with the half braiding coming from the pivotal structure \cite{mwcenter}.  
	
	After all these explanations, we conclude that for a spherical finite tensor category $\cat{A}$ the complex~\eqref{eqnkappacx} is dual to the complex
	\begin{align}
	\cat{A}(I,I)\to	\cat{A}(ZI,I)\to \cat{A}(Z^2 I,I) \to \cat{A}(Z^3I,I) \to \dots 
		\end{align}
	for the central monad $Z:\cat{A}\to\cat{A}$, i.e.\ we obtain \eqref{eqndydef} with unit coefficients.
	Let us record this:
	
		\begin{corollary}\label{corDY}
		Let $\cat{A}$ be a spherical finite tensor category.
		For $\Sigma = \mathbb{S}^2$ the complex from Theorem~\ref{thmmcg} calculates the dual of Davydov-Yetter cohomology of $\cat{A}$.
	\end{corollary}
	
Again, let us emphasize
that the complex exists and makes sense regardless of whether $\cat{A}$ is finite and spherical.
We argue that in this case it is still what one should call the Davydov-Yetter complex of a cp-rigid cyclic associative algebra in $\PrL$.
The technical subtleties mentioned above are an artifact of the overall framework, namely the fact that the hom functors do not function as pairings in a world of cocontinuous functors.

	\spaceplease
	
	\section{Factorization homology of cp-ribbon categories\label{secfhmoduli}}
	In order to work out the connection between the complex in Theorem~\ref{thmmcg} and moduli algebras, we give in this section
	an account of factorization homology of cp-ribbon categories.
	Many of the results presented in this section are generalizations of results in \cite{bzbj,bzbj2,brochierwoike,brownhaioun,mwskein,brownhaioun2}.  
	We give them not only for the next section, but also because these generalizations will be important in follow-up work and will have some consequences interesting in their own right.
	
	Suppose that $\cat{A}$ is a cp-ribbon category.
	In some cases, it makes sense to consider the finite rigid case: We say that $\cat{A} \in \PrL$ is a \emph{finite ribbon category} if the compact objects of $\cat{A}$ form a finite ribbon category in the sense of \cite{etingofostrik,egno}. 
	 Suppose further that $\Sigma$ is a connected surface with $p$ marked intervals in its boundary and $q$ parametrized boundary circles.
	We may then calculate the factorization homology $\int_\Sigma \cat{A}$ of $\cat{A}$; it comes with the structure of a module category over $\cat{A}^{\boxtimes p}\boxtimes \left( \int_{\mathbb{S}^1} \cat{A}\right)^{\boxtimes q}$ that we denote by $\act$ \cite[Section~2]{bzbj}.  
	The stacking of cylinders makes $\int_{\mathbb{S}^1 }\cat{A}$ a monoidal category, and the band functor $L:\cat{A}\to \int_{\mathbb{S}^1 }\cat{A}$ is monoidal. The images $LP$ of compact projective objects $P\in\cp(\cat{A})$ are compact projective generators and rigid by the monoidality of $L$, see also \cite[Definition-Proposition 4.7]{bjsdualizability}. This immediately implies:
	
		\begin{lemma}\label{lemmacprigid}
		The category $\cat{A}^{\boxtimes p}\boxtimes \left( \int_{\mathbb{S}^1} \cat{A}\right)^{\boxtimes q}$ with the monoidal product of $\cat{A}$ and the stacking monoidal product is a cp-pivotal tensor category. 
	\end{lemma}

	Let $p+q\ge 1$.
	Using the internal hom
	$\HOM_{{\int_{\Sigma} \cat{A}}}(-,-): \left( {\int_{\Sigma} \cat{A}} \right)^\op \boxtimes \int_{\Sigma} \cat{A} \to \cat{A}^{\boxtimes p}\boxtimes \left( \int_{\mathbb{S}^1} \cat{A}\right)^{\boxtimes q}$ for the action $\act$, one can define the \emph{moduli algebra} $\moduli_\Sigma = \END_{\int_{\Sigma}\cat{A}}(\cat{O}_{\Sigma}^\cat{A})$ as the internal endomorphism algebra of the quantum structure sheaf $\cat{O}_{\Sigma}^\cat{A}$~\cite[Section~5.2]{bzbj}; this generalizes earlier definitions~\cite{agsmoduli,asmoduli}. Classically, only the case $p=1$ and $q=0$ is considered, but it makes sense to treat the general case.

	\begin{remark}\label{remnotexact}
		Generally, the action of $\cat{A}^{\boxtimes p}\boxtimes \left( \int_{\mathbb{S}^1} \cat{A}\right)^{\boxtimes q}$ on $\int_\Sigma \cat{A}$ is not exact. Actually, in the cofactorizable case \cite[Section~3.3]{bjss} (e.g.\ a finite ribbon category with non-degenerate braiding),
		$ \int_{\mathbb{S}^1} \cat{A} \simeq \END_{\PrL}(\cat{A})$ as a monoidal category, and for the disk with parametrized boundary the $\int_{\mathbb{S}^1} \cat{A}$-action on $\cat{A}$ amounts to the evaluation $\END_{\PrL}(\cat{A})\boxtimes\cat{A}\to \cat{A}$ that by construction is cocontinuous, but not continuous. This also means that generally $\int_{\mathbb{S}^1} \cat{A}$ is not even compact rigid. Otherwise, the action with a compact object in $\int_{\mathbb{S}^1} \cat{A}$ would have a left and a right adjoint because of the strong module property of internal
		 homs, see \cite[Lemma 2.10]{dss} or its generalization in Lemma~\ref{lemmacplax}. But this would make the action exact.
		Note that even in the finite case, this problem persists: Then the compact objects of $\int_{\mathbb{S}^1} \cat{A}$ would form a finite category \cite[Theorem 3.3]{dss}, but the action is still not exact generally. 
		In summary, the annulus category of cp-ribbon categories provides a class of examples of cp-pivotal categories that are generally not compact rigid. 
		\end{remark}

		We can now give the cp-generalization for the monadic reconstruction of factorization homology in \cite{bzbj}. We will also allow for slightly more flexible types of reconstruction over parametrized circles.

		\begin{theorem}\label{thmmodulialgebras}
			For a cp-ribbon category $\cat{A}$ and a connected surface $\Sigma$ with $p$ marked intervals in its boundary and $q$ parametrized
			boundary circles such that $p+q\ge 1$, 
			the quantum structure sheaf $\qss$ is an
			$\cat{A}^{\boxtimes p} \boxtimes \left(\int_{\mathbb{S}^1} \cat{A}\right)^{\boxtimes q}$-progenerator, i.e.\ the adjunction
			between $- \act\qss : \cat{A}^{\boxtimes p} \boxtimes \left(\int_{\mathbb{S}^1} \cat{A}\right)^{\boxtimes q} \to \int_\Sigma \cat{A}$ and
			$\HOM _{\int_\Sigma \cat{A}} (        \qss,-           )    : \int_\Sigma \cat{A} \to \cat{A}^{\boxtimes p} \boxtimes \left(\int_{\mathbb{S}^1} \cat{A}\right)^{\boxtimes q}$ is monadic and induces an equivalence
			\begin{align}
				\int_\Sigma \cat{A} \ra{\simeq}  {}_{\cat{A}^{\boxtimes p} \boxtimes \left(\int_{\mathbb{S}^1} \cat{A}\right)^{\boxtimes q}}\catf{mod-}\moduli_\Sigma \ ,  
			\end{align}
			as left
			$\cat{A}^{\boxtimes p} \boxtimes \left(\int_{\mathbb{S}^1} \cat{A}\right)^{\boxtimes q}$-module category,
			to the category of right modules over the
			moduli algebra $\moduli_\Sigma = \END_{\int_\Sigma \cat{A}}(\qss)$
			in $\cat{A}^{\boxtimes p} \boxtimes \left(\int_{\mathbb{S}^1} \cat{A}\right)^{\boxtimes q}$.
		\end{theorem}

		\begin{proof}
			Consider the objects
			\begin{align}
				\label{eqnobjectPQ}	(P_1 \boxtimes \dots \boxtimes P_p \boxtimes LQ_1\boxtimes \dots \boxtimes LQ_q) \act \qss \quad \text{with}\quad P_1,\dots,P_p,Q_1,\dots,Q_q \in \cp(\cat{A}) \ . 
			\end{align}
			It follows from Corollary~\ref{cormonadmap} and the description of $\int_\Sigma \cat{A}$ as the cocompletion of the admissible skein category of $\Sigma$ in \cite[Corollary 3.12]{brownhaioun} (this is a generalization of the result of \cite{cooke} to the cp-rigid setting for which the `classical' skeins involving all objects are replaced with \emph{admissible skeins} in the sense of \cite{asm})
			that the objects \eqref{eqnobjectPQ} are compact projective generators for $\int_\Sigma \cat{A}$.
			This tells us that $-\act \qss$ sends the compact projective 
			generators 
			$P_1 \boxtimes \dots \boxtimes P_p \boxtimes LQ_1\boxtimes \dots \boxtimes LQ_q$
			of the monoidal category $\cat{A}^{\boxtimes p} \boxtimes \left(\int_{\mathbb{S}^1} \cat{A}\right)^{\boxtimes q}$,
			 which is cp-rigid by Lemma~\ref{lemmacprigid},
			to compact projective generators of $\int_\Sigma \cat{A}$
			(of course, not all compact projective objects of $\int_{\mathbb{S}^1} \cat{A}$ are of the form $LQ$ for $Q\in\cp(\cat{A})$, but they are 
			summands of such objects
			as can be seen using Corollary~\ref{cormonadmap} and \cite[Lemma 4.3.3]{borceux}).
			
			Now Corollary~\ref{correconstruction} tells 
			us that the adjunction $-\act \qss \dashv \HOM_{\int_\Sigma   \cat{A}    }(\qss,-)$ is monadic, which implies that $\HOM_{\int_\Sigma   \cat{A}    }(\qss,-)$ is faithful and cocontinuous, thereby making
			$\qss$ an $\cat{A}^{\boxtimes p} \boxtimes \left(\int_{\mathbb{S}^1} \cat{A}\right)^{\boxtimes q}$-progenerator. 
			The monadicity result for module categories (Theorem~\ref{thmmonadicity}) finishes the proof.
		\end{proof}

	A concrete description of the algebras $\moduli_\Sigma$ is given in \cite{bzbj,bzbj2} in the compact rigid case, and in \cite{brownhaioun} in the cp-rigid case (but without the above reconstruction result; it is however mentioned in \cite{brownhaioun2} without proof). If in Theorem~\ref{thmmodulialgebras} $p=1$ and $q=0$, then \begin{align}
		\moduli_\Sigma \cong \mathbb{F}^{\otimes (2g+n-1)}\label{eqnmodulialgebra}\end{align} if $\Sigma$ has genus $g$ and $n$ boundary components, where $\mathbb{F}=\int^{P\in \cp(\cat{A})} P^\vee \otimes P$ is (a generalization of) Lyubashenko's coend \cite{lyu}; we refer to \cite[Section~5]{bzbj} for the algebra structure. 
	In particular, $\int_{\mathbb{S}^1} \cat{A}\simeq {}_\cat{A}\catf{mod-}\mathbb{F}$, with the monoidal product being the relative tensor product over $\mathbb{F}$. 
	
	We can now calculate factorization homology of cp-ribbon categories also for closed surfaces; we refer to the comments after the proof for an overview of
	how this relates to the results known from \cite{bzbj,bzbj2}:

	\begin{theorem}[Quantum Hamiltonian reduction in the cp-rigid case]\label{thmqhr}
		Let $\Sigma$ be a connected closed surface, written as $\mathbb{D}^2 \cup_{\mathbb{S}^1}
		\Sigma^\circ =\Sigma$, where $\Sigma^\circ$ is obtained from $\Sigma$ by removing an open disk.
		Then $\moduli_{\Sigma^\circ}$ and $I$ inherit an $\mathbb{F}$-module structure, and
		\begin{align}
			\int_\Sigma \cat{A} \simeq I\catf{-mod}_{{}_\cat{A}\catf{mod-}\mathbb{F}}\catf{-}\moduli_{\Sigma^\circ} \label{eqnbimodulecat}
			\end{align} is equivalent to the category of $I$-$\moduli_{\Sigma^\circ}$-bimodules in ${}_\cat{A}\catf{mod-}\mathbb{F}$.
			The skein algebra $\SkAlg_\cat{A}(\Sigma)=\End_{\int_\Sigma \cat{A}}(\qss)$ of the closed surface $\Sigma$ is given by the invariant algebra
			\begin{align}
				\SkAlg_\cat{A}(\Sigma)\cong \cat{A}(I,  I\otimes_\mathbb{F} \moduli_{\Sigma^\circ}    ) \ . \label{eqnskeinalgebra}
				\end{align}
				If $\cat{A}$ is a finite ribbon category, then $\int_\Sigma \cat{A}$ is a finite category.
		\end{theorem}
	
	\begin{proof}
			From the parametrized boundary circle of $\Sigma^\circ$,
			we obtain an action $-\actcor -: \int_{\mathbb{S}^1} \cat{A}\boxtimes \int_{\Sigma^\circ} \cat{A}\to \int_{\Sigma_{\circ}} \cat{A}$
			that we compare with the action
			$-\act - : \cat{A}\boxtimes \int_{\Sigma^\circ} \cat{A}\to \int_{\Sigma_{\circ}} \cat{A}$ obtained by marking an interval around the base point of the circle.
			By construction we have
		\begin{align}
			LP \actcor - \cong P \act - \label{eqnactions0}
		\end{align}
		for $P\in\cp(\cat{A})$ by the definition of the band functor $L:\cat{A}\to\int_{\mathbb{S}^1} \cat{A}$.
		Using the internal hom
		\begin{align} \HOM_{{\int_{\Sigma^\circ} \cat{A}}}(-,-): \left( {\int_{\Sigma^\circ} \cat{A}} \right)^\op \boxtimes \int_{\Sigma^\circ} \cat{A} \to \int_{\mathbb{S}^1} \cat{A} \ , 
		\end{align} consider the algebra $\mathfrak{A}_{\Sigma^\circ} := \END_{ {\int_{\Sigma_{\circ}} \cat{A}}}(       \cat{O}_{\Sigma_{\circ}}^\cat{A}      ) \in \int_{\mathbb{S}^1} \cat{A}$. 
		In order to justify the statement that $\moduli_{\Sigma^\circ}$ inherits an $\mathbb{F}$-module structure (and hence also $I$ in the case when $\Sigma ^\circ$ is a disk), we need to prove $R\mathfrak{A}_{\Sigma^\circ}\cong \moduli_{\Sigma^\circ}$ for the right 
		adjoint $R:\int_{\mathbb{S}^1}\cat{A}\to\cat{A}$, which becomes the forgetful functor under $\int_{\mathbb{S}^1}\cat{A}\simeq {}_\cat{A}\catf{mod-}\mathbb{F}$. 
		To this end, we calculate
		\begin{align}
			\cat{A}(P, R\mathfrak{A}_{\Sigma^\circ}) &\cong \Hom_{\int_{\mathbb{S}^1} \cat{A}} (LP,    \END_{ {\int_{\Sigma^\circ} \cat{A}}}(       \cat{O}_{\Sigma^\circ}^\cat{A}      )   )\\&\cong  \Hom_{{\int_{\Sigma^\circ} \cat{A}}}
			(LP\actcor    \cat{O}_{\Sigma^\circ}^\cat{A}  , \cat{O}_{\Sigma^\circ}^\cat{A}                  ) \\&\cong  
			\Hom_{{\int_{\Sigma^\circ} \cat{A}}}
			(P\act    \cat{O}_{\Sigma^\circ}^\cat{A}  , \cat{O}_{\Sigma^\circ}^\cat{A}                  ) \quad \text{with~\eqref{eqnactions0}}  \\&\cong 
			\cat{A}(P, 
			\moduli_{\Sigma^\circ}) \ . 
		\end{align}
		This allows us to conclude $R\mathfrak{A}_{\Sigma^\circ}\cong \moduli_{\Sigma^\circ}$ as desired. 
		
		We use this and Theorem~\ref{thmmodulialgebras} to calculate as in \cite[Section~5]{bzbj2} via excision: 
		\begin{align}
		\label{eqnqhr}	\int_\Sigma \cat{A} \simeq \cat{A}\boxtimes_{\int_{\mathbb{S}^1} \cat{A}} \int_{\Sigma^\circ} \cat{A}\simeq 
			\left(  I\catf{-mod}_{{}_\cat{A}\catf{mod-}\mathbb{F}}  \right)
			\boxtimes_{ {}_\cat{A}\catf{mod-}\mathbb{F}  }    \left( {}_{ {}_\cat{A}\catf{mod-}\mathbb{F}  }\catf{mod-}\moduli_{\Sigma^\circ}\right) \simeq I\catf{-mod}_{{}_\cat{A}\catf{mod-}\mathbb{F}}\catf{-}\moduli_{\Sigma^\circ}  
			\end{align}
			The last step follows from \cite[Theorems 4.3.2.7 \& 4.8.4.6]{higheralgebra}. 
			
			For the proof of \eqref{eqnskeinalgebra}, observe that for any monoidal category $(\cat{C},\odot,1) \in \PrL$ and algebras $A,B \in \cat{C}$, the endomorphism algebra of $A\odot B$ as an $A$-$B$-bimodule is simply $\cat{C}(1,A\odot B)$. Now apply this to $\cat{C}={}_\cat{A}\catf{mod-}\mathbb{F}$ (this means  $\odot = \otimes_{\mathbb{F}}$ and $1=\mathbb{F}$), $A=I$ and $B=\moduli_{\Sigma^\circ}$ to find
			\begin{align}
				\SkAlg_\cat{A}(\Sigma) \cong \Hom_{    {}_\cat{A}\catf{mod-}\mathbb{F}     } (\mathbb{F} , I\otimes_\mathbb{F} \moduli_{\Sigma^\circ} )\cong \cat{A}(I,I\otimes_\mathbb{F} \moduli_{\Sigma^\circ} ) \ . 
				\end{align} 
				
				In order to see that $\int_\Sigma \cat{A}$ is a finite category if $\cat{A}$ is finite ribbon, consider the free bimodule 
				 functor
				\begin{align}
					{}_\cat{A}\catf{mod-}\mathbb{F} \to I\catf{-mod}_{{}_\cat{A}\catf{mod-}\mathbb{F}}\catf{-}\moduli_{\Sigma^\circ} \ .  \end{align}
					Since ${}_\cat{A}\catf{mod-}\mathbb{F} $ is finite (Remark~\ref{remnotexact}), and since the forgetful functor is exact and faithful, we can use \cite[Lemma 1.6]{dss} to see that the category of bimodules on the right-hand side is finite too.
		\end{proof}
	
	The $\mathbb{F}$-module structure on moduli algebras is constructed in \cite[Section~5]{bzbj2} via \emph{quantum moment maps}, and \eqref{eqnbimodulecat} is proved there in the compact rigid case.
	Skein algebras of surfaces with boundary are calculated in \cite[Corollary 3.15]{brownhaioun}, leaving open the case of closed surfaces.
	The closed case was treated in \cite[Theorem 5.4]{bzbj2} in the compact rigid case. 
	The term \emph{quantum Hamiltonian reduction} 
for	calculations for closed surfaces  
as in \eqref{eqnqhr}
	was used in \cite{bzbj2}.

	\spaceplease
	\section{Davydov-Yetter homology of ribbon categories\label{secribbon2}}
	In this section, let $\cat{A}$ be a finite ribbon category.
	Let $\Sigma_{g,1}$ be a connected surface of genus $g$
	 with 
	one boundary component carrying a marked interval. 
	Then the evaluation of the modular extension $\Ao$ on $\Sigma_{g,1}$ yields a right exact functor $\Ao(\Sigma_{g,1};-):\cat{A}\to\vect$.
	
	With the quantum structure sheaf $\cat{O}_{\Sigma_{g,1}}^\cat{A}\in\int_{\Sigma_{g,1}} \cat{A}$ and the 
	$\cat{A}$-action $-\act - : \cat{A}\boxtimes \int_{\Sigma_{g,1}}\cat{A}\to\int_{\Sigma_{g,1}}\cat{A}$
	on $\int_{\Sigma_{g,1}}\cat{A}$ coming from a marked interval on the boundary circle,
	one defines the moduli algebra $\moduli_g = \END_{\int_{\Sigma_{g,1}} \cat{A}} (    \cat{O}_{\Sigma_{g,1}}^\cat{A}   )$ as discussed in Section~\ref{secfhmoduli}.

	The moduli algebra
	$\moduli_g \in\cat{A}$ canonically inherits a half braiding
	that we obtain by transforming the $\mathbb{F}$-module structure from Theorem~\ref{thmqhr}
	(coming from the action $\actcor$ of the annulus category) into a half braiding via the Higman map.
	This means
	$\moduli_g=U\widetilde{\moduli}_g$ for $\widetilde{\moduli}_g \in Z(\cat{A})$  at the level of objects. 
	Note that $\moduli_g=U\widetilde{\moduli}_g$ holds \emph{as algebras} only with respect to the monoidal product on $Z(\cat{A})$ inherited from the stacking product of $\int_{\mathbb{S}^1} \cat{A}$ via the Higman map. This will not agree with the `usual' monoidal product of the Drinfeld center.

		Recall that 
	a finite tensor category is called \emph{unimodular}
	if its distinguished invertible object from \cite{eno-d}
	is isomorphic to the monoidal unit.
	Such a trivialization of the distinguished invertible object
	is unique up to scalar,
	 and we assume it  to be fixed.

	\begin{proposition}\label{propmodulialgebras}
		For a unimodular finite ribbon category $\cat{A}$, we have mapping class group equivariant isomorphisms
		\begin{align}
			\label{eqnfirstiso}	\Ao(\Sigma_{g,1};X)&\cong   \Hom_{\int_{\Sigma_{g,1}} \cat{A}} (   X\act \cat{O}_{\Sigma_{g,1}}^\cat{A} , 
			\cat{O}_{\Sigma_{g,1}}^\cat{A}
			)^*\cong \cat{A} (   X,\moduli_g
			)^*  \quad \text{for}\quad X \in \cat{A} \ , \\
			\label{eqnsecondiso}		\blockA(\Sigma_{g,1};Y) &\cong \Hom_{\int_{\Sigma_{g,1}} \cat{A}} (   Y\actcor \cat{O}_{\Sigma_{g,1}}^\cat{A} , 
			\cat{O}_{\Sigma_{g,1}}^\cat{A}
			)^*\cong \Hom_{\int_{\mathbb{S}^1} \cat{A}} (   Y,\widetilde{\moduli}_g
			)^*  \quad \text{for}\quad Y \in \int_{\mathbb{S}^1} \cat{A} \  ,  
		\end{align}
		where for
		 the first isomorphism we equip $\Sigma_{g,1}$ with a marked interval while for the second one we parametrize the boundary circle. 
		 In \eqref{eqnsecondiso}, we see $\widetilde{\moduli}_g$ as an object in $\int_{\mathbb{S}^1} \cat{A}$ via the Higman map. 
	\end{proposition}

	\begin{proof}
		As a key ingredient, we will use the holographic principle \cite[Theorem 6.1]{correlators} that tells us
			\begin{align}\label{eqnH}
			\Ao(\Sigma_{g,1};-) \cong \Hom_{\int_{\Sigma_{g,1}} \cat{A}} (    \cat{O}_{\Sigma_{g,1}}^\cat{A} , 
			- \act \cat{O}_{\Sigma_{g,1}}^\cat{A}
			)
		\end{align} on  projective objects;
		this a priori applies in the $\Lexf$-valued case (finite categories and left exact functors) and needs to be dualized.

			Unimodularity of $\cat{A}$ and the chosen trivialization
		of the distinguished
		invertible object make $\int_{\Sigma_{g,1}} \cat{A}$ a pivotal $\cat{A}$-module category \cite[Theorem 3.11 \& Theorem 4.7]{becerrawoike} and hence endow
		the projective objects of $\int_{\Sigma_{g,1}}\cat{A}$
		with a 
		 Calabi-Yau structure coming from mapping class group invariant traces, see \cite{relserre} for the notion of a pivotal module category.
		For $P\in\Proj\cat{A}$ and the projective object $P\act \cat{O}_{\Sigma_{g,1}}^\cat{A}\in \int_{\Sigma_{g,1}}\cat{A}$ this implies
		\begin{align}
			\Ao(\Sigma_{g,1};P)\stackrel{\eqref{eqnH}}{\cong} \Hom_{\int_{\Sigma_{g,1}} \cat{A}} ( \cat{O}_{\Sigma_{g,1}}^\cat{A},  P\act \cat{O}_{\Sigma_{g,1}}^\cat{A}) \cong  \Hom_{\int_{\Sigma_{g,1}} \cat{A}} (   P\act \cat{O}_{\Sigma_{g,1}}^\cat{A} , 
			\cat{O}_{\Sigma_{g,1}}^\cat{A}
			)^* \cong \cat{A} (   P,\moduli_g
			)^*  \ . 
		\end{align} 
		Since $\Hom_{\int_{\Sigma_{g,1}} \cat{A}} (   -\act \cat{O}_{\Sigma_{g,1}}^\cat{A} , 
		\cat{O}_{\Sigma_{g,1}}^\cat{A}
		)^*$ and $ \cat{A} (   -,\moduli_g
		)^*$ are right exact, \eqref{eqnfirstiso} follows.
		With \eqref{eqnactions0} and the fact that $\blockA(\Sigma_{g,1};-)$ needs to be right exact, \eqref{eqnsecondiso} follows as well.
	\end{proof}

	\begin{corollary}\label{coruribbon0}
		For a unimodular finite ribbon category $\cat{A}$, the complex $\C_*(\Sigma)$ calculates the dual of the Davydov-Yetter cohomology
		$H^*_\catf{DY}(\cat{A};  I , \widetilde{\moduli}_g    )$. Hence, $H^*_\catf{DY}(\cat{A};  I , \widetilde{\moduli}_g  )$ inherits an action of the mapping class group $\Map(\Sigma)$ of the closed surface $\Sigma$. 
	\end{corollary}

One may use \cite[Theorem 6.1]{correlators} to conclude that the action of $\Map(\Sigma)$ is induced by the action of the mapping class group of the surface with one additional parametrized boundary component on $\moduli_g$ through algebra maps~\cite[Proposition 5.19]{bzbj}.
The `hard' part --- and this is very much in analogy to \cite{svea2} --- is the proof that this action in fact descends  to $\Map(\Sigma)$.
As far as we see, one really needs  Theorem~\ref{thmmcg} for this; we do not see a proof directly at the level of the moduli algebra.

 \begin{proof}[\slshape Proof of Corollary~\ref{coruribbon0}]
 	For a closed surface $\Sigma$, Proposition~\ref{propmodulialgebras} and \eqref{eqnblockres} imply
 	$\Ao(\Sigma_{n+1})\cong \cat{A} (   Z^nI,\moduli_g
 	)^* $, where
 	 $Z:\cat{A}\to\cat{A}$ is  the central monad. 
 	With $Z=UF$ and Lemma~\ref{lemmaZtop}, we arrive at
 	\begin{align}	\cat{A} (   Z^nI,\moduli_g
 		)\cong 	\cat{A} (   (UF)^nI,U\widetilde{\moduli}_g
 		) 
 		\cong Z(\cat{A}) (     F(UF)^n UI,      \widetilde{\moduli}_g    ) \cong Z(\cat{A}) (     (FU)^{n+1} I,      \widetilde{\moduli}_g    )
 	\end{align}
 	We finish the proof by using the description \eqref{eqndydef} of Davydov-Yetter cohomology in \cite{ghs} (again, one may pass through \cite{fgs-dy} as well).
 \end{proof}
 
  Let us spell out a slightly more explicit version of Corollary~\ref{coruribbon0} using \eqref{eqnmodulialgebra}:
	
	\begin{corollary}\label{coruribbon}
		For a unimodular finite ribbon category $\cat{A}$, the complex $\C_*(\Sigma)$ for a closed genus $g$ surface calculates the dual of the Davydov-Yetter cohomology
		$H^*_\catf{DY}\left(\cat{A};  I , \widetilde{\mathbb{F}^{\otimes 2g}}    \right)$. 
		Consequently, $H^*_\catf{DY}\left(\cat{A};  I , \widetilde{\mathbb{F}^{\otimes 2g}}    \right)$ comes canonically with an action of the mapping class group $\Map(\Sigma)$ of the closed surface of genus $g$.
		For $g=1$, this produces an action of the modular group $\SL(2,\mathbb{Z})$ on the Davydov-Yetter cohomology with the elliptic double as coefficient.
	\end{corollary}
	
	The tilde on $\mathbb{F}^{\otimes 2g}$ is a reminder of the needed half braiding inherited from the quantum moment map.

	\begin{remark}[Ocneanu rigidity]\label{remocneanu}
		In this remark, we collect some directions, but
		 also immediate limitations for a generalization of \emph{Ocneanu rigidity} \cite{eno-fusion,egno}, i.e.\ the vanishing of Davydov-Yetter cohomology of fusion categories
		 in every non-zero degree if we work over an algebraically closed field (we did that throughout the article) that is also of characteristic zero.
	As a generalization, one can ask when $H_n^\cat{A}(\Sigma)=0$ for $n>0$ for the homologies from
	Theorem~\ref{thmmcg}
	(again, let us issue a warning that the strict connection to Davydov-Yetter cohomology is only present in the finite case, but we have argued why we consider these homologies the correct generalization if one works relative to a cyclic structure and inside $\PrL$).
	One may now try to generalize the 
	elegant proof of Ocneanu rigidity based on the central monad given in \cite{ghs}: 	Let $\cat{A}$ be a cp-rigid cyclic associative algebra in $\PrL$
	(over an algebraically
	closed field; we do  not yet assume that the ground field has characteristic zero)
			and $Z$ its central monad with its free $Z$-algebra functor $F:\cat{A}\to \cat{A}^Z$ left adjoint to the forgetful functor $U:\cat{A}^Z \to \cat{A}$. 
			If $\int_{\mathbb{S}^1} \cat{A}$ (or, equivalently, $Z(\cat{A})$) is semisimple, then the quasi-isomorphism
			$
			|X_\bullet| \ra{\simeq} X
			$ of differential graded $Z$-algebras
			from Lemma~\ref{lemmasimplicial}
			is a homotopy equivalence.
			Indeed, by assumption and  by Corollary~\ref{cormonadmap}  $\cat{A}^Z$ is semisimple.
			This means that $|X_\bullet| \ra{\simeq} X$ is a quasi-isomorphism between
			 differential graded $Z$-algebras that are degree-wise projective
			and hence bifibrant in the model structure in \cite[Theorem 2.3.11]{hovey}, thereby making the quasi-isomorphism a homotopy equivalence by the Whitehead Theorem, see e.g.~\cite[Theorem 1.10]{goerssjardine}.
		For every closed surface $\Sigma$, this implies together with Corollary~\ref{cordegreezero}
			\begin{align}
			\label{eqnHA}	H_n^\cat{A}(\Sigma) \cong \left\{ \begin{array}{ll}
					\blockA(\Sigma) \ , & \text{for} \ n=0 \ , \\
					0 \ , & \text{for}\ n\ge 1 \ . 
				\end{array}
				\right.
			\end{align}
			This leaves us with the question of when $Z(\cat{A})$ is semisimple. 
			If $\cat{A}$ is a fusion category in characteristic zero, this is true \cite[Theorem~9.3.2]{egno}.
			This recovers the usual Ocneanu rigidity in the same way as in \cite{ghs}.
			Unfortunately, 
			the semisimplicity of $\cat{A}$ will not imply the semisimplicity of $Z(\cat{A})$ outside of the finite setting, even over the complex numbers:
			If $\cat{A}$ is given by representations of a reductive algebraic group, then the description of the annulus category in \cite{bzbj} tells us that $Z(\cat{A})$ is not necessarily semisimple. 
		\end{remark}

	\begin{remark}[Alternative approaches and future directions]\label{remsemisimplicial}
		Let $\Sigma$ be a connected closed surface.
		Denote by $\Gamma_n(\Sigma)$ for $n\ge 0$
		the subgroup of the mapping class group $\Map(\Sigma_{n+1})$ consisting of 
		isotopy classes of diffeomorphisms $\Sigma_{n+1} \to \Sigma_{n+1}$ preserving each puncture separately.
		For $0\le i\le n$, there is a group morphism $\partial_i : \Gamma_{n}(\Sigma) \to \Gamma_{n-1}(\Sigma)$ forgetting the puncture with number $i$, where the $n+1$ punctures are enumerated as $0,1,\dots,n$. 
		These maps $\partial_i$ endow $[n] \mapsto \Gamma_n(\Sigma)$ with the structure of a semisimplicial group.
		Recall that a semisimplicial object is a simplicial object, but without the degeneracy maps. 
		We refer e.g.~to~\cite{ebertrandalwilliams} for more background on semisimplicial objects.
		In the situation of Proposition~\ref{propso},
		there is a $\Gamma_n(\Sigma)$-action on  $\Ao(\Sigma_{n+1})$.
		These mapping class group actions are compatible with the face maps thanks to Corollary~\ref{corforgetful}, i.e.\
		they provide an action of the semisimplicial group $[n]\mapsto \Gamma_n(\Sigma)$ on the semisimplicial vector space underlying the simplicial vector space $[n]\mapsto \Ao(\Sigma_{n+1})$. 	
		We had originally tried, with the support of AI tools, to extract from the literature further information on the semisimplicial group $[n]\mapsto \Gamma_n(\Sigma)$, with the goal of
		 understanding higher structures on the complex obtained by evaluation of $\Ao$ on punctured surfaces, but this turned out to be way more involved than we had anticipated: Through conversations with Claude, we were at least able to conclude that $\Map(\Sigma)$ acts on the homology of any simplicial vector space  on which  $[n]\mapsto \Gamma_n(\Sigma)$ acts
		(this was not at all in reference to $\Ao(\Sigma_{*+1})$). 
		As an abstract result, this still seems potentially valuable,
		 and it also leads to the $\Map(\Sigma)$-action on homology, but for the simplicial object of Proposition~\ref{propso}, it is a bit of a detour because we may work directly with the action of
		 the mapping class group of $\Sigma$ with one boundary component, from which the $\Map(\Sigma)$-action
		  is then obtained by using the capping and the Birman sequence as in \cite{svea2}. 
		For the construction of higher structures and possibly actions of the diffeomorphism groups of the sphere and the torus, the methods could still be helpful. This is, however, entirely beyond the scope of the present article.
	\end{remark}

	\spaceplease
	
	\small	

	\vspace*{0.3cm} \noindent  \textsc{Ludwig-Maximilians-Universität München, Department für Physik,	Theresienstraße 37,	D-80333 München,	Germany} \\ \textsc{Université Bourgogne Europe, CNRS, IMB UMR 5584, F-21000 Dijon, France}

\end{document}

%% file: mydiagrams.tikzstyles
\tikzstyle{black dot}=[fill=black, draw=black, shape=circle, minimum size=3pt, inner sep=0pt]
\tikzstyle{reddot}=[fill=red, draw=red, shape=circle, minimum size=3pt, inner sep=0pt]
\tikzstyle{black dot small}=[fill=black, draw=black, shape=circle, minimum size=2pt, inner sep=0pt]
\tikzstyle{fblack dot}=[fill=black, draw=red, shape=circle, minimum size=2pt, inner sep=0pt]
\tikzstyle{wbox}=[fill=white, draw=black, shape=rectangle, minimum height=0.5cm, minimum width=0.01cm]
\tikzstyle{bbox}=[fill=white, draw=blue, shape=rectangle, minimum height=0.5cm, minimum width=0.01cm]
\tikzstyle{rbox}=[fill=white, draw=red, shape=rectangle, minimum height=0.5cm, minimum width=0.01cm]
\tikzstyle{bwbox}=[draw=blue, shape=rectangle, minimum width=2cm, minimum height=0.5cm]
\tikzstyle{bbwbox}=[draw=blue, shape=rectangle, minimum width=1cm, minimum height=1cm]
\tikzstyle{big white circle}=[fill=white, draw=black, shape=circle, minimum width=0.75cm]
\tikzstyle{white dot big}=[fill=white, draw=black, shape=circle, inner sep=1pt]
\tikzstyle{white dot}=[fill=white, draw=black, shape=circle, minimum size=3pt, inner sep=0pt]
\tikzstyle{flat box}=[fill=white, draw=black, shape=rectangle, minimum width=1.3cm, minimum height=0.5cm,fill=morphismcolor]
\tikzstyle{square}=[fill=white, draw=black, shape=rectangle]
\tikzstyle{flat box 2}=[fill=white, draw=black, shape=rectangle, minimum height=0.5cm, minimum width=0.01cm,fill=morphismcolor]
\tikzstyle{bigbox}=[fill=white, draw=black, shape=rectangle, minimum height=0.5cm, minimum width=0.8cm,fill=white]
\tikzstyle{over }=[front]
\tikzstyle{theta}=[fill=blue, draw=blue, shape=ellipse, minimum height=6pt, minimum width=6pt, inner sep=0pt]
\tikzstyle{thetabig}=[fill=blue, draw=blue, shape=ellipse, minimum width=1cm, minimum height=0.01cm]
\tikzstyle{thetainv}=[fill=blue, draw=red, shape=ellipse, minimum height=6pt, minimum width=6pt, inner sep=0pt]
\tikzstyle{thetabinv}=[fill=blue, draw=red, shape=ellipse, minimum width=1cm, minimum height=0.01cm]
\tikzstyle{bigdisk}=[draw=black, shape=circle, minimum width=0.5cm]
\tikzstyle{wdisk}=[shape=circle, minimum width=0.48cm,fill=white]
\tikzstyle{bigdisk2}=[draw=black, fill=lightgray, shape=circle, minimum width=3cm]
\tikzstyle{little disk}=[fill=white, draw=black, shape=circle, minimum width=0.5cm]

\tikzstyle{mid arrow}=[-, postaction={on each segment={mid arrow}}]
\tikzstyle{end arrow}=[->]
\tikzstyle{barrow}=[<->]
\tikzstyle{mover}=[-, link]
\tikzstyle{string}=[-, draw=blue,postaction={on each segment={mid arrow}}]
\tikzstyle{stringd}=[-, dotted,draw=blue,postaction={on each segment={mid arrow}}]
\tikzstyle{red}=[-,draw=red]
\tikzstyle{mydots}=[-,dotted,dashed,draw=gray]
\tikzstyle{mydotsblack}=[-,dotted,dashed,draw=black]
\tikzstyle{open}=[-, line width=1pt,draw=blue]
\tikzstyle{redopen}=[-, line width=1pt,draw=red]
\tikzstyle{yellowopen}=[-, line width=1pt,draw=yellow]
\tikzstyle{greenopen}=[-, line width=1pt,draw=green]
\tikzstyle{thick}=[-,line width=1pt]
\tikzstyle{rarrow}=[->,draw=red]
\tikzstyle{red mid arrow}=[-, draw={rgb,255: red,214; green,42; blue,51}, postaction={on each segment={mid arrow}}, line width=1pt]
\tikzstyle{RED}=[-, draw={rgb,255: red,214; green,42; blue,51}]
\tikzstyle{REDthick}=[-, draw={rgb,255: red,214; green,42; blue,51},line width=2.5pt]
\tikzstyle{REDdashed}=[-,dashed, draw={rgb,255: red,214; green,42; blue,51}]
\tikzstyle{REDarrow}=[->, draw={rgb,255: red,214; green,42; blue,51}]
\tikzstyle{darrow}=[->,dotted]
\tikzstyle{blue}=[-, draw=blue]
\tikzstyle{blue mid arrow}=[-, draw={rgb,255: red,23; green,37; blue,167}, postaction={on each segment={mid arrow}}, line width=1pt]
\tikzstyle{over}=[-, link]
\tikzstyle{bover}=[-, blink]
\tikzstyle{mover}=[-, link]
\tikzstyle{mapsto}=[{|->}]

%% file: cyclic-cp-dy.bbl
\begin{thebibliography}{MSWY26}
	
	\bibitem[AF15]{AF}
	D.~Ayala and J.~Francis.
	\newblock {Factorization homology of topological manifolds}.
	\newblock {\em J. Top.}, 8(4):1045--1084, 2015.
	
	\bibitem[AGS96]{agsmoduli}
	A.~Alekseev, H.~Grosse, and V.~Schomerus.
	\newblock {Combinatorial quantization of the {H}amiltonian {C}hern-{S}imons
		theory {II}}.
	\newblock {\em Comm. Math. Phys.}, 174(3):561--604, 1996.
	
	\bibitem[Agu00]{aguiar}
	M.~Aguiar.
	\newblock {A note on strongly separable algebras}.
	\newblock {\em Bol. Acad. Nac. Cienc.}, 65:51--60, 2000.
	
	\bibitem[ALSW25]{alsw}
	R.~Allen, S.~Lentner, C.~Schweigert, and S.~Wood.
	\newblock {Duality structures for module categories of vertex operator algebras
		and the {F}eigin-{F}uchs boson}.
	\newblock {\em Selecta Math. New Ser.}, 31(36), 2025.
	
	\bibitem[AS96]{asmoduli}
	A.~Alekseev and V.~Schomerus.
	\newblock {Representation theory of {C}hern-{S}imons observables}.
	\newblock {\em Duke Math. J.}, 85(2):447--510, 1996.
	
	\bibitem[AW22]{ghost}
	R.~Allen and S.~Wood.
	\newblock Bosonic ghostbusting: The bosonic ghost vertex algebra admits a
	logarithmic module category with rigid fusion.
	\newblock {\em Comm. Math. Phys.}, 390:959--1015, 2022.
	
	\bibitem[BCJF15]{bcjf}
	M.~Brandenburg, A.~Chirvasitu, and T.~Johnson-Freyd.
	\newblock Reflexivity and dualizability in categorified linear algebra.
	\newblock {\em Theory Appl. Cat.}, 30(23):808--835, 2015.
	
	\bibitem[BD13]{bd}
	M.~Boyarchenko and V.~Drinfeld.
	\newblock A duality formalism in the spirit of {G}rothendieck and {V}erdier.
	\newblock {\em Quantum Top.}, 4(4):447--489, 2013.
	
	\bibitem[BH26a]{brownhaioun2}
	J.~Brown and B.~Ha\"ioun.
	\newblock The impact of admissibility conditions in non-semisimple skein
	theory.
	\newblock arXiv:2612.18346 [math.QA], 2026.
	
	\bibitem[BH26b]{brownhaioun}
	J.~Brown and B.~Ha\"ioun.
	\newblock Skein categories in non-semisimple settings.
	\newblock {\em Selecta Mathematica}, 32(2):34, 2026.
	
	\bibitem[Bir74]{birman}
	J.~Birman.
	\newblock {\em Braids, Links, and Mapping Class Groups}.
	\newblock Princeton University Press, 1974.
	
	\bibitem[BJ17]{brochierjordane}
	A.~Brochier and D.~Jordan.
	\newblock {Fourier transform for quantum $D$-modules via the punctured torus
		mapping class group}.
	\newblock {\em Quantum Top.}, 8:361--379, 2017.
	
	\bibitem[BJS21]{bjsdualizability}
	A.~Brochier, D.~Jordan, and N.~Snyder.
	\newblock {On dualizability of braided tensor categories}.
	\newblock {\em Compositio Math.}, 157(3):435--483, 2021.
	
	\bibitem[BJSS21]{bjss}
	A.~Brochier, D.~Jordan, P.~Safronov, and N.~Snyder.
	\newblock {Invertible braided tensor categories}.
	\newblock {\em Algebr. Geom. Top.}, 21(4):2107--2140, 2021.
	
	\bibitem[Bor94]{borceux}
	F.~Borceux.
	\newblock {\em Handbook of Categorical Algebra, Volume 2: Categories and
		Structures}, volume~51 of {\em Encyclopedia of Math. and its Applications}.
	\newblock Cambridge University Press, 1994.
	
	\bibitem[Bro09]{broue}
	M.~Broué.
	\newblock Higman's criterion revisited.
	\newblock {\em Michigan Math. J.}, 58:125--179, 2009.
	
	\bibitem[BSZ25]{bsz}
	S.~Barkan, J.~Steinebrunner, and A.~Y. Zhang.
	\newblock Open {2D TFT}s admit initial open-closed extensions.
	\newblock arXiv:2509.02553 [math.AT], 2025.
	
	\bibitem[BV12]{bruguieresvirelizier}
	A.~Bruguières and A.~Virelizier.
	\newblock {Quantum double of Hopf monads and categorical centers}.
	\newblock {\em Trans. Am. Math. Soc.}, 364(3):1225--1279, 2012.
	
	\bibitem[BW26a]{becerrawoike}
	J.~Becerra and L.~Woike.
	\newblock Pivotal module categories, factorization homology and modular
	invariant modified traces.
	\newblock {\em Math. Z.}, 314(62), 2026.
	
	\bibitem[BW26b]{brochierwoike}
	A.~Brochier and L.~Woike.
	\newblock A classification of modular functors via factorization homology.
	\newblock {\em Geom. Top.}, 30(6):2157--2216, 2026.
	
	\bibitem[BZBJ18a]{bzbj}
	D.~Ben-Zvi, A.~Brochier, and D.~Jordan.
	\newblock {Integrating quantum groups over surfaces}.
	\newblock {\em J. Top.}, 11(4):874--917, 2018.
	
	\bibitem[BZBJ18b]{bzbj2}
	D.~Ben-Zvi, A.~Brochier, and D.~Jordan.
	\newblock {Quantum character varieties and braided module categories}.
	\newblock {\em Selecta Math.}, 24:4711--4748, 2018.
	
	\bibitem[CGPM23]{asm}
	F.~Costantino, N.~Geer, and B.~Patureau-Mirand.
	\newblock Admissible skein modules.
	\newblock arXiv:2302.04493 [math.GT], 2023.
	
	\bibitem[Coo23]{cooke}
	J.~Cooke.
	\newblock Excision of skein categories and factorisation homology.
	\newblock {\em Adv. Math.}, 414:108848, 2023.
	
	\bibitem[Cos04]{costello}
	K.~Costello.
	\newblock The {A}-infinity operad and the moduli space of curves.
	\newblock arXiv:math/0402015 [math.AG], 2004.
	
	\bibitem[CY98]{craneyetterdeform}
	L.~Crane and D.~Yetter.
	\newblock Deformations of (bi)tensor categories.
	\newblock {\em Cahiers de topologie et géométrie différentielle
		catégoriques}, 39(3):163--180, 1998.
	
	\bibitem[Dav97]{davydov1}
	A.~Davydov.
	\newblock Twisting of monoidal structures.
	\newblock arXiv:q-alg/9703001, 1997.
	
	\bibitem[DS07]{daystreet}
	B.~Day and R.~Street.
	\newblock Centres of monoidal categories of functors.
	\newblock In Alexei Davydov, Michael Batanin, Michael Johnson, Stephen Lack,
	and Amnon Neeman, editors, {\em Categories in algebra, geometry and
		mathematical physics}, volume 431 of {\em Cont. Math. Ser.}, pages 187--202.
	Amer. Math. Soc., 2007.
	\newblock Conference on Categories in Algebra, Geometry and Mathematical
	Physics held in Honor of Ross Street's 60th Birthday.
	
	\bibitem[DSPS19]{dss}
	C.~L. Douglas, C.~Schommer-Pries, and N.~Snyder.
	\newblock {The balanced tensor product of module categories}.
	\newblock {\em Kyoto J. Math.}, 59(1):167--179, 2019.
	
	\bibitem[DSPS20]{dsps}
	C.~L. Douglas, C.~Schommer-Pries, and N.~Snyder.
	\newblock {Dualizable Tensor Categories}.
	\newblock {\em Mem. Amer. Math. Soc.}, 268(1308), 2020.
	
	\bibitem[EGNO15]{egno}
	P.~Etingof, S.~Gelaki, D.~Nikshych, and V.~Ostrik.
	\newblock {\em Tensor categories}, volume 205 of {\em Math. Surveys Monogr.}
	\newblock Am. Math. Soc., 2015.
	
	\bibitem[ENO04]{eno-d}
	P.~Etingof, D.~Nikshych, and V.~Ostrik.
	\newblock {An analogue of Radford's $S^4$ formula for finite tensor
		categories}.
	\newblock {\em Int. Math. Res. Not.}, 2004(54):2915--2933, 2004.
	
	\bibitem[ENO05]{eno-fusion}
	P.~Etingof, D.~Nikshych, and V.~Ostrik.
	\newblock {On fusion categories}.
	\newblock {\em Ann. Math.}, 162:581--642, 2005.
	
	\bibitem[EO04]{etingofostrik}
	P.~Etingof and V.~Ostrik.
	\newblock {Finite tensor categories}.
	\newblock {\em Mosc. Math. J.}, 4(3):627--654, 2004.
	
	\bibitem[ERW19]{ebertrandalwilliams}
	J.~Ebert and O.~Randal-Williams.
	\newblock {Semi-simplicial spaces}.
	\newblock {\em Algebr. Geom. Topol.}, 19:2099--2150, 2019.
	
	\bibitem[FGS24]{fgs-dy}
	M.~Faitg, A.~Gainutdinov, and C.~Schweigert.
	\newblock Davydov-{Y}etter cohomology and relative homological algebra.
	\newblock {\em Selecta Math. New Ser.}, 30(26), 2024.
	
	\bibitem[FGSS18]{cardycase}
	J.~Fuchs, T.~Gannon, G.~Schaumann, and C.~Schweigert.
	\newblock {The logarithmic {C}ardy case: Boundary states and annuli}.
	\newblock {\em Nucl. Phys. B}, 930:287--327, 2018.
	
	\bibitem[FM12]{farbmargalit}
	B.~Farb and D.~Margalit.
	\newblock {\em A Primer on Mapping Class Groups}, volume~49 of {\em Princeton
		Math. Series}.
	\newblock Princeton University Press, 2012.
	
	\bibitem[FSY25]{fsy-sn}
	J.~Fuchs, C.~Schweigert, and Y.~Yang.
	\newblock {String-net models for pivotal bicategories}.
	\newblock {\em Theory Appl. Cat.}, 44(17):474--543, 2025.
	
	\bibitem[FSY26]{fsy-double}
	J.~Fuchs, C.~Schweigert, and Y.~Yang.
	\newblock Modular functors and {CFT} correlators via double categories.
	\newblock arXiv:2605.03708 [math.QA], 2026.
	
	\bibitem[Gai15]{gaitsgory}
	D.~Gaitsgory.
	\newblock Sheaves of categories and the notion of 1-affineness.
	\newblock In T.~Pantev, C.~Simpson, B.~Toën, M.~Vaquié, and G.~Vezzosi,
	editors, {\em Stacks and categories in geometry, topology, and algebra},
	volume 643 of {\em Contemporary Mathematics}, pages 127--225. Amer. Math.
	Soc., 2015.
	
	\bibitem[GHS23]{ghs}
	A.~Gainutdinov, J.~Haferkamp, and C.~Schweigert.
	\newblock Davydov-{Y}etter cohomology, comonads and {O}cneanu rigidity.
	\newblock {\em Adv. Math.}, 414(108853), 2023.
	
	\bibitem[Gia11]{giansiracusa}
	J.~Giansiracusa.
	\newblock {The framed little 2-discs operad and diffeomorphisms of
		handlebodies}.
	\newblock {\em J. Top.}, 4(4):919--941, 2011.
	
	\bibitem[GJ09]{goerssjardine}
	P.~Goerss and J.~Jardine.
	\newblock {\em Simplicial homotopy theory}.
	\newblock Birkhäuser, 2009.
	
	\bibitem[GJS23]{skeinfin}
	S.~Gunningham, D.~Jordan, and P.~Safronov.
	\newblock {The finiteness conjecture for skein modules}.
	\newblock {\em Invent. Math.}, 232:301--363, 2023.
	
	\bibitem[GK95]{gk}
	E.~Getzler and M.~Kapranov.
	\newblock Cyclic operads and cyclic homology.
	\newblock In R.~Bott and S.-T. Yau, editors, {\em Conference proceedings and
		lecture notes in geometry and topology}, pages 167--201. Int. Press, 1995.
	
	\bibitem[GKPM22]{mtrace}
	N.~Geer, J.~Kujawa, and B.~Patureau-Mirand.
	\newblock {M-traces in (non-unimodular) pivotal categories}.
	\newblock {\em Algebr. Represent. Theor.}, 25:759--776, 2022.
	
	\bibitem[GRW09]{grw}
	M.~Gaberdiel, I.~Runkel, and S.~Wood.
	\newblock {Fusion rules and boundary conditions in the $c = 0$ triplet model}.
	\newblock {\em J. Phys. A}, 42(325403), 2009.
	
	\bibitem[Hir03]{hirschhorn}
	P.~Hirschhorn.
	\newblock {\em Model Categories and Their Localizations}, volume~99 of {\em
		Math. Surveys Monographs}.
	\newblock Amer. Math. Soc., 2003.
	
	\bibitem[Hov99]{hovey}
	M.~Hovey.
	\newblock {\em Model Categories}, volume~63 of {\em Math. Surveys Monographs}.
	\newblock Amer. Math. Soc., 1999.
	
	\bibitem[Kas95]{kassel}
	C.~Kassel.
	\newblock {\em Quantum Groups}, volume 155 of {\em Graduate Texts in Math.}
	\newblock Springer, 1995.
	
	\bibitem[Kin26]{kinnear}
	P.~Kinnear.
	\newblock {Non-semisimple Crane-Yetter theory varying over the character
		stack}.
	\newblock {\em Adv. Math.}, 503(111187), 2026.
	
	\bibitem[Kir11]{kirillovsn}
	A.~Kirillov.
	\newblock String-net model of {T}uraev-{V}iro invariants.
	\newblock arXiv:1106.6033 [math.AT], 2011.
	
	\bibitem[KL01]{kl}
	T.~Kerler and V.~V. Lyubashenko.
	\newblock {\em Non-Semisimple Topological Quantum Field Theories for
		3-Manifolds with Corners}, volume 1765 of {\em Lecture Notes in Math.}
	\newblock Springer, 2001.
	
	\bibitem[LMSS23]{svea2}
	S.~Lentner, S.~N. Mierach, C.~Schweigert, and Y.~Sommerhäuser.
	\newblock {\em Hochschild cohomology, codular tensor categories, and mapping
		class groups {I}}, volume~44 of {\em SpringerBriefs Math. Phys.}
	\newblock Springer, 2023.
	
	\bibitem[Lur]{higheralgebra}
	J.~Lurie.
	\newblock Higher algebra.
	\newblock Available at https://www.math.ias.edu/\~{}lurie/papers/HA.pdf.
	
	\bibitem[LW05]{levinwen}
	M.~A. Levin and X.-G. Wen.
	\newblock {String-net condensation: A physical mechanism for topological
		phases}.
	\newblock {\em Phys. Rev. B}, 71:045110, 2005.
	
	\bibitem[Lyu95a]{lyubacmp}
	V.~V. Lyubashenko.
	\newblock {Invariants of 3-manifolds and projective representations of mapping
		class groups via quantum groups at roots of unity}.
	\newblock {\em Comm. Math. Phys.}, 172:467--516, 1995.
	
	\bibitem[Lyu95b]{lyu}
	V.~V. Lyubashenko.
	\newblock {Modular transformations for tensor categories}.
	\newblock {\em J. Pure Appl. Alg.}, 98:279--327, 1995.
	
	\bibitem[Lyu96]{lyulex}
	V.~V. Lyubashenko.
	\newblock {Ribbon abelian categories as modular categories}.
	\newblock {\em J. Knot Theory and its Ramif.}, 5(3):311--403, 1996.
	
	\bibitem[ML98]{maclane}
	S.~Mac~Lane.
	\newblock {\em Categories for the working mathematician}, volume~5 of {\em
		Graduate Texts in Mathematics}.
	\newblock Springer, 1998.
	\newblock Second edition.
	
	\bibitem[MSWY26]{sn}
	L.~Müller, C.~Schweigert, L.~Woike, and Y.~Yang.
	\newblock The {L}yubashenko modular functor for {D}rinfeld centers via
	non-semisimple string-nets.
	\newblock {\em Adv. Math.}, 488:110770, 2026.
	
	\bibitem[MW23]{cyclic}
	L.~Müller and L.~Woike.
	\newblock {Cyclic framed little disks algebras, {G}rothendieck-{V}erdier
		duality and handlebody group representations}.
	\newblock {\em Quart. J. Math.}, 74(1):163--245, 2023.
	
	\bibitem[MW24a]{mwansular}
	L.~Müller and L.~Woike.
	\newblock {Classification of {C}onsistent {S}ystems of {H}andlebody {G}roup
		{R}epresentations}.
	\newblock {\em Int. Math. Res. Not.}, 2024(6):4767--4803, 2024.
	
	\bibitem[MW24b]{mwcenter}
	L.~Müller and L.~Woike.
	\newblock The distinguished invertible object as ribbon dualizing object in the
	{D}rinfeld center.
	\newblock {\em Selecta Math. New Ser.}, 30(98), 2024.
	
	\bibitem[MW25]{envas}
	L.~Müller and L.~Woike.
	\newblock Categorified open topological field theories.
	\newblock {\em Proc. Amer. Math. Soc.}, 153:2381--2396, 2025.
	
	\bibitem[MW26a]{mwskein}
	L.~Müller and L.~Woike.
	\newblock Admissible skein modules and ansular functors: A comparison.
	\newblock {\em Ann. Fac. Sci. Toulouse Math.}, 35(2):517--542, 2026.
	
	\bibitem[MW26b]{voaribgraph}
	L.~Müller and L.~Woike.
	\newblock Modular functors with singularities from vertex operator algebras
	beyond rigidity and finiteness.
	\newblock arXiv:2608.28579 [math.QA], 2026.
	
	\bibitem[Ost03]{ostrik03}
	V.~Ostrik.
	\newblock {Module categories, weak Hopf algebras and modular invariants}.
	\newblock {\em Transf. Groups}, 8(2):177--206, 2003.
	
	\bibitem[PS13]{pontoshulman}
	K.~Ponto and M.~Shulman.
	\newblock {Shadows and traces in bicategories}.
	\newblock {\em J. Homotopy Relat. Struct.}, 8:151--200, 2013.
	
	\bibitem[RGW14]{grw-proc}
	I.~Runkel, M.~Gaberdiel, and S.~Wood.
	\newblock Logarithmic bulk and boundary conformal field theory and the full
	centre construction.
	\newblock In Chengming Bai, J{\"u}rgen Fuchs, Yi-Zhi Huang, Liang Kong, Ingo
	Runkel, and Christoph Schweigert, editors, {\em Conformal Field Theories and
		Tensor Categories}, pages 93--168, Berlin, Heidelberg, 2014. Springer Berlin
	Heidelberg.
	
	\bibitem[Rie16]{riehlcat}
	E.~Riehl.
	\newblock {\em Category Theory in Context}.
	\newblock Dover Publications Inc., 2016.
	
	\bibitem[RST24]{rst}
	I.~Runkel, C.~Schweigert, and Y.~H. Tham.
	\newblock Excision for spaces of admissible skeins.
	\newblock arXiv:2407.09302 [math.QA], 2024.
	
	\bibitem[Shi17]{shimizuunimodular}
	K.~Shimizu.
	\newblock {On unimodular finite tensor categories}.
	\newblock {\em Int. Math. Res. Not.}, 2017(1):277--322, 2017.
	
	\bibitem[Shi23a]{relserre}
	K.~Shimizu.
	\newblock {Relative Serre functor for comodule algebras}.
	\newblock {\em J. Alg.}, 634:237--305, 2023.
	
	\bibitem[Shi23b]{shimizuribbon}
	K.~Shimizu.
	\newblock {Ribbon structures of the {D}rinfeld center of a finite tensor
		category}.
	\newblock {\em Kodai Math. J.}, 46(1):75--114, 2023.
	
	\bibitem[SS23]{shibatashimizu}
	T.~Shibata and K.~Shimizu.
	\newblock Modified traces and the {N}akayama functor.
	\newblock {\em Algebr. Represent. Theory}, 26:513--551, 2023.
	
	\bibitem[SW23]{tracesw}
	C.~Schweigert and L.~Woike.
	\newblock The trace field theory of a finite tensor category.
	\newblock {\em Algebr. Represent. Theory}, 26:1931--1949, 2023.
	
	\bibitem[Wei94]{weibel}
	C.~Weibel.
	\newblock {\em An Introduction to Homological Algebra}.
	\newblock Cambridge University Press, 1994.
	
	\bibitem[Woi25a]{correlators}
	L.~Woike.
	\newblock The construction of correlators in finite rigid logarithmic conformal
	field theory.
	\newblock arXiv:2507.22841 [math.QA], 2025.
	
	\bibitem[Woi25b]{microcosm}
	L.~Woike.
	\newblock The cyclic and modular microcosm principle.
	\newblock {\em Canad. J. Math. (online first)}, 2025.
	
	\bibitem[Yer26]{yeralopen}
	D.~Yeral.
	\newblock Open modular functors from non-finite tensor categories.
	\newblock arXiv:2602.03519 [math.QA], 2026.
	
	\bibitem[Yet01]{yetter2}
	D.~Yetter.
	\newblock {\em Functorial Knot Theory -- {C}ategories of Tangles, Coherence,
		Categorical Deformations, and Topological Invariants}, volume~26 of {\em
		Series on Knots and Everything}.
	\newblock World Scientific, 2001.
	
	\bibitem[Yet03]{yetter1}
	D.~Yetter.
	\newblock Abelian categories of modules over a (lax) monoidal functor.
	\newblock {\em Adv. Math.}, 174:266--309, 2003.
	
\end{thebibliography}
